\documentclass[11pt,letterpaper]{article}

\usepackage[margin=1.15in]{geometry}
\usepackage{amsmath,amssymb,amsthm}
\usepackage{tikz}
\usepackage[hidelinks]{hyperref}

\newtheorem{theorem}{Theorem}
\newtheorem{proposition}{Proposition}[section]
\newtheorem{lemma}{Lemma}[section]
\theoremstyle{definition}
\newtheorem{definition}{Definition}
\newtheorem{example}{Example}[section]

\title{Rigidity of Simple Riemannian Manifolds from Semidefinite Boundary Hessians of Distance Difference Functions}
\author{Yuchao Yi}
\date{}

\begin{document}

\maketitle

\begin{abstract}
We study rigidity of simple Riemannian manifolds of dimension $n\geq 3$
using the boundary Hessian of the distance difference function
$R(x,y,p)=d_2(y,p)-d_1(x,p)$, where $x$ and $y$ are interior points of
the two manifolds and $p$ lies on their identified boundary $\Sigma$.
Suppose the induced boundary metrics agree. If, for every interior pair
$(x,y)$, the boundary Hessian of $R(x,y,\cdot)$ is semidefinite at
every critical point, with either sign allowed, then there is an
isometry extending the boundary identification. If the boundary
distance functions also agree, it suffices to impose semidefiniteness
at critical zeros, where both $R(x,y,p)$ and $d_pR(x,y,p)$ vanish.
\end{abstract}

\section{Introduction}
\label{sec:introduction}

We study rigidity of simple Riemannian manifolds by comparing distances
from interior points to a common boundary.

\begin{definition}[Simple manifold]
\label{def:simple-manifold}
A smooth compact connected Riemannian $n$-manifold $(M,g)$ with nonempty smooth
boundary $\Sigma$ is \emph{simple} if
\begin{enumerate}
    \item its boundary is strictly convex,
    \item all geodesics are nontrapping,
    \item there are no conjugate points.
\end{enumerate}
Strict convexity means that
$g(\nabla_u\nu,u)>0$ for every $p\in\Sigma$ and every nonzero
$u\in T_p\Sigma$, where $\nu$ is the outward unit normal. Nontrapping means
that each unit-speed geodesic through the interior reaches the boundary in
finite time in both directions. The absence of conjugate points means that
no nonzero Jacobi field along a geodesic segment vanishes at both endpoints,
including for segments with endpoints on $\Sigma$.
\end{definition}

Among manifolds with strictly convex boundary, simplicity is equivalent to
being diffeomorphic to a closed $n$-dimensional ball and having a unique
geodesic joining any two points, with smooth dependence on its endpoints.
The unique geodesics are minimizing~\cite[Theorem~3.8.2 and Propositions~3.8.4--3.8.5]{PaternainSaloUhlmann2023}.

Let $(M_i,g_i)$, $i=1,2$, be simple $n$-dimensional manifolds with $n\geq 3$.
We use $\Sigma$ for the common boundary obtained by identifying their
boundaries via a diffeomorphism. Write $M_i^\circ$ for the interior and
$d_i$ for the Riemannian distance on $M_i$.

\begin{definition}[Distance difference function]
\label{def:distance-difference}
For $x\in M_1^\circ$ and $y\in M_2^\circ$, the \emph{distance difference
function} is the function $R(x,y,\cdot)\colon\Sigma\to\mathbb R$ given by
\begin{equation}
\label{eq:distance-difference}
R(x,y,p)=d_2(y,p)-d_1(x,p), \qquad p\in\Sigma.
\end{equation}
Its differential in the boundary variable is denoted by $d_pR(x,y,p)$.
\end{definition}

We write $\operatorname{Hess}_{\Sigma,p}R(x,y,\cdot)$ for the Hessian in
the boundary variable at $p$, with $x$ and $y$ held fixed. At a critical
point, where $d_pR(x,y,p)=0$, this is an intrinsic symmetric bilinear form
on $T_p\Sigma$, independent of the connection used to compute it.

\begin{theorem}[Critical-point Hessian criterion]
\label{thm:no-nondegenerate-saddles}
Let $(M_1,g_1)$ and $(M_2,g_2)$ be simple manifolds of dimension $n\geq 3$.
Assume that their boundaries are identified by a diffeomorphism under which
the induced boundary metrics agree. The following are equivalent.
\begin{enumerate}
\item[(i)] There is an isometry $F\colon M_1\to M_2$ extending the boundary
identification.
\item[(ii)] For every $(x,y)\in M_1^\circ\times M_2^\circ$, the boundary
Hessian of $R(x,y,\cdot)$ is semidefinite at each critical point. Either
sign is allowed and may vary with $(x,y,p)$.
\item[(iii)] For almost every $(x,y)\in M_1^\circ\times M_2^\circ$ with
respect to product Riemannian volume, the function $R(x,y,\cdot)$ has
exactly two critical points.
\end{enumerate}
\end{theorem}

Equality of the boundary distance functions allows us to weaken
condition~\textup{(ii)} of Theorem~\ref{thm:no-nondegenerate-saddles}.
The \emph{boundary rigidity problem} asks whether the boundary distance
function determines the manifold up to a boundary-fixing isometry.

\begin{definition}[Boundary distance function]
\label{def:boundary-distance}
The \emph{boundary distance function} of $(M,g)$ is the restriction
$d_g|_{\Sigma\times\Sigma}$ of the Riemannian distance $d_g$ on $M$.
\end{definition}

\begin{definition}[Boundary rigidity]
\label{def:boundary-rigidity}
Once the boundaries of two manifolds have been identified, an isometry
between them is \emph{boundary-fixing} if it extends the identification.
A manifold $(M,g)$ is \emph{boundary rigid} in a given class if every member
of the class with the same boundary distance function admits a
boundary-fixing isometry onto $(M,g)$.
\end{definition}

Michel conjectured that every simple manifold is boundary rigid within
the class of simple manifolds~\cite{Michel1981}. We discuss known cases in
Section~\ref{subsec:history}.
A \emph{critical zero} of $R(x,y,\cdot)$ is a point $p\in\Sigma$ at which
$R(x,y,p)=0$ and $d_pR(x,y,p)=0$.

\begin{theorem}[Zero-level Hessian criterion]
\label{thm:semidefinite-critical-zeros}
Let $(M_1,g_1)$ and $(M_2,g_2)$ be simple $n$-dimensional Riemannian
manifolds with $n\geq 3$, whose boundaries are identified by a diffeomorphism
under which the boundary distance functions agree. The following are
equivalent.
\begin{enumerate}
\item[(i)] There is an isometry $F\colon M_1\to M_2$ extending the boundary
identification.
\item[(ii)] For every $(x,y)\in M_1^\circ\times M_2^\circ$, the boundary
Hessian of $R(x,y,\cdot)$ is semidefinite at each critical zero. Either
sign is allowed and may vary with $(x,y,p)$.
\item[(iii)] For every $(x,y)\in M_1^\circ\times M_2^\circ$, the boundary
Hessian of $R(x,y,\cdot)$ vanishes at each critical zero.
\end{enumerate}

In dimension three, $T_p\Sigma$ is two-dimensional, so the semidefiniteness
condition is equivalent to nonnegativity of the determinant of the
boundary Hessian at each critical zero.
\end{theorem}

\subsection{Main ideas of the proofs}
\label{subsec:proof-ideas}

We will prove both Theorem~\ref{thm:no-nondegenerate-saddles} and Theorem~\ref{thm:semidefinite-critical-zeros}
in the order
\textup{(ii)} $\Rightarrow$ \textup{(i)} $\Rightarrow$ \textup{(iii)} $\Rightarrow$ \textup{(ii)}.
The emphasis is on the first implication,
which is the main new result of this paper.

Both proofs use the common induced boundary metric. In
Theorem~\ref{thm:no-nondegenerate-saddles}, equality of the induced metrics
is a hypothesis. In Theorem~\ref{thm:semidefinite-critical-zeros}, it follows
from equality of the boundary distances, this is a classical result.
Thus, we may assume that the induced boundary metrics agree
via the identification of the boundaries.
Since the common boundary metric lets us match the inward unit directions by their tangential
covectors, the natural idea is to attempt constructing the isometry by composing the inverse
$g_1$-exponential map based at a boundary point $p$ with the
$g_2$-exponential map based at the same point.
Even though this is quite standard, we will give a brief description 
here for the sake of completeness.
We also mention that simplicity of the manifolds greatly simplifies
the construction, since the geodesic for any two points is unique and minimizing, and
the manifold is diffeomorphic to a ball.

Write $S_zM_i$ and $S_z^*M_i$ for the unit tangent and
cotangent spheres at $z$, and let $\xi_i(z,p)\in T_p^*\Sigma$ be the
tangential restriction of the initial unit covector of the geodesic
from $p$ to $z$. For $\xi\in T_p^*\Sigma$ of norm less than one,
write $\gamma_i(p,\xi,t)=\exp_p^{g_i}(t u_i)$, where $u_i$ is the
inward $g_i$-unit vector with $g_i(u_i,\cdot)|_{T_p\Sigma}=\xi$.

Fix $x\in M_1^\circ$. For each $v\in S_xM_1$, follow its geodesic
backward to a boundary point $p$. The inverse exponential at $p$
gives the direction toward $x$, whose tangential covector is
$\xi_1(x,p)$. Transferring this covector to $g_2$ and applying its
exponential map gives the matched ray. If the two manifolds are indeed
isometric, then the possible target must be on this ray:
\[
y=\gamma_2(p,\xi_1(x,p),s(p)),
\qquad 0<s(p)<\text{first exit time}.
\]
We point out here that by first variation,
\begin{equation}
\label{eq:distance-difference-first-variation}
d_pR(x,y,p)=\xi_1(x,p)-\xi_2(y,p).
\end{equation}
Thus $p$ is critical for every $y$ on its matched ray.

By construction, the source geodesics all pass through $x$.
However, a priori the matched rays in
$M_2$ may cross at different points as in
Figure~\ref{fig:common-geodesic-matching}.

\par\smallskip
\noindent\begin{minipage}{\linewidth}
\makeatletter
\def\@captype{figure}
\makeatother
\centering
\begin{tikzpicture}[
  x=1cm,y=1cm,line cap=round,line join=round,
  outline/.style={draw=black!55,thick,fill=black!3},
  upper ray/.style={draw=blue!65!black,thick},
  middle ray/.style={draw=teal!75!black,thick},
  lower ray/.style={draw=orange!85!black,thick},
  every node/.style={font=\small,inner sep=2pt}
]
  \begin{scope}
    \draw[outline] (0,0) ellipse (2.25 and 1.35);
    \draw[upper ray] (-1.591,0.955) -- (1.591,-0.955);
    \draw[middle ray] (-2.25,0) -- (2.25,0);
    \draw[lower ray] (-1.591,-0.955) -- (1.591,0.955);
    \fill (-1.591,0.955) circle (1.2pt) node[above left] {$p_1$};
    \fill (-2.25,0) circle (1.2pt) node[left] {$p_2$};
    \fill (-1.591,-0.955) circle (1.2pt) node[below left] {$p_3$};
    \fill (0,0) circle (1.7pt) node[above,yshift=2pt] {$x$};
    \node at (0,-1.69) {$M_1$};
  \end{scope}
  \draw[black!60,->,thick] (2.59,0.26) -- (3.61,0.26);
  \begin{scope}[xshift=6.20cm]
    \draw[outline] (0,0) ellipse (2.25 and 1.35);
    \draw[upper ray] (-1.591,0.955)
      .. controls (-1.00,0.60) and (0.55,0.32) .. (2.039,-0.571);
    \draw[middle ray] (-2.25,0) -- (2.25,0);
    \draw[lower ray] (-1.591,-0.955)
      .. controls (-1.00,-0.60) and (-0.45,0.57) .. (0.770,1.269);
    \fill (-1.591,0.955) circle (1.2pt) node[above left] {$p_1$};
    \fill (-2.25,0) circle (1.2pt) node[left] {$p_2$};
    \fill (-1.591,-0.955) circle (1.2pt) node[below left] {$p_3$};
    \node at (0,-1.69) {$M_2$};
  \end{scope}
\end{tikzpicture}
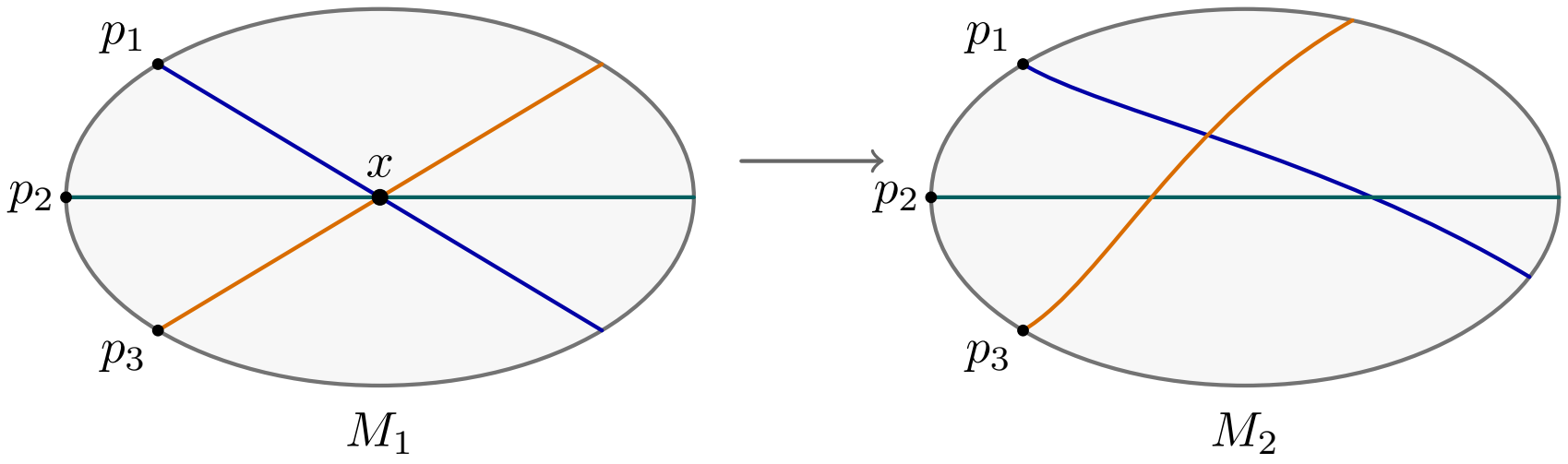
\caption{Three geodesics through $x$ and their matched rays in $M_2$.
The rays of each color start at the same boundary point with the same
tangential covector. On the right, different pairs cross at different
points.}
\label{fig:common-geodesic-matching}
\end{minipage}

If the two manifolds are indeed isometric, then the matched rays
must all pass through a common point $y$,
which will be the image of $x$ under the isometry.
Thus, the problem reduces to the following question:
\emph{can we find what condition would supply a choice of travel time $s(p)$ for all boundary points $p$
so that all the matched rays, each at time $s(p)$, pass through a common point $y$?}
The two proofs use different criteria to select a point on each matched ray
and different arguments to show that the selected points coincide.

\subsubsection{Theorem~\ref{thm:no-nondegenerate-saddles}: we should travel
until focusing occurs}
\label{subsubsec:theorem-one-ideas}

We have mentioned that for any point along the matched ray,
the boundary point $p$ is critical for $R(x,y,\cdot)$.
We show that the boundary Hessian of $R(x,y,\cdot)$ at
$p$ starts positive definite and decreases strictly
in the order on quadratic forms as $y$ moves along the ray.
In particular, if the Hessian becomes singular at some point,
then the semidefiniteness condition forces all eigenvalues to
pass through zero together.
If such a time occurs, we choose it as $s(p)$ and refer to
it as the \emph{focus time}.
We call the corresponding point the \emph{focus point}, and it is
our candidate for the image of $x$ under the isometry.

So far, we have not established that a focus time must occur for every $p$,
nor have we shown that the focus points for different $p$ must coincide.
We will solve this by showing the following three things.
\begin{enumerate}
  \item The focus points for different $p$ must coincide whenever they exist.
  \item If $x$ is sufficiently close to the boundary, then for some $p$,
  the focus point exists.
  \item The set of $x$ for which focus points exist is open and closed.
\end{enumerate}
Together, these facts imply that the focus point exists for every $x$
and is independent of $p$.
We will then show that the map sending $x$ to the focus point is 
indeed an isometry extending the boundary identification.

Among the three steps, the first one is the most subtle.
We will show that the differential of the map sending $p$ to the corresponding
focus point has rank at most one.
In particular, if the rank is precisely one for some $p$, then its image
is locally a one-dimensional curve.
We show that this leads locally to an $(n-2)$-dimensional
set of boundary points $p$ whose matched rays pass through
a common focus point on the curve and are all tangent to the curve.
For $n\geq 3$, this contradicts uniqueness of a geodesic with given initial data.
As a result, the differential of the focus map must vanish,
and the focus points for different $p$ must coincide by connectedness of the boundary.

The detailed proof is carried out in Section~\ref{sec:proof-no-saddle}.

\subsubsection{Theorem~\ref{thm:semidefinite-critical-zeros}: we should travel the
same distance as the source}
\label{subsubsec:theorem-two-ideas}

On a simple manifold, the boundary distance function determines the lens
data (Proposition~\ref{prop:lens-boundary-distance}), so the lens data agree.
A more natural choice of travel time along the matched ray is
to run for the same distance as the source, that is, $s(p)=d_1(x,p)$.
We denote the corresponding point on the matched ray by $y(p)$.
Certainly, this still does not guarantee that the rays arrive at a common
point at their respective times $s(p)$, so the endpoint $y(p)$ may still depend
on $p$.
Instead, we will show that the set of $x$ for which $y(p)$ is independent of $p$
is nonempty, open, and closed. This would imply that $y(p)$ is independent of $p$
for all $x$, and we may then argue that the resulting map is an isometry.

This time, the most subtle part is to show that the set is open.
Indeed, nonemptiness follows from the local boundary rigidity result in
\cite{StefanovUhlmannVasy2021}, and closedness follows from continuity.
To show openness, consider a limit point $x_0$ of the set. By closedness,
$x_0$ belongs to the set. Let $y_0$ be the common arrival point for $x_0$.
If $x$ is sufficiently close to $x_0$, then every $y(p)$ will be close to $y_0$.
Choose coordinates near $y_0$ and let $\omega(p)\in\mathbb S^{n-1}$
be the normalized terminal covector of the geodesic from $p$ to $y(p)$
as in \eqref{eq:normalized-covector}. For $x$ close to $x_0$, the map
$p\mapsto\omega(p)$ is a diffeomorphism
(see Section~\ref{subsec:angular-coordinates}). Thus, with $x$ fixed,
we may write $Y(\omega)$ for the coordinate vector of $y(p(\omega))$.
In other words, we are using the normalized terminal covector $\omega$
as a new parameter to parametrize the chosen points $y(p)$.

Define $X_\epsilon(\omega)=\omega+\epsilon Y(\omega)$ for $|\epsilon|$ small.
We show that $X_\epsilon$ parametrizes a convex body with support function
$1+\epsilon f$, where $f(\omega)=Y(\omega)\cdot\omega$. Moreover, we relate
the lens data and the boundary Hessian of $R$ to
the volume variation of the convex body.
Specifically, the lens data will show that $f$ is odd. For all small
$|\epsilon|$, this implies that the convex shape has constant width $2$
and that the first variation vanishes. The boundary Hessian condition
will show that the second variation of the volume is nonnegative.
In fact, the integrand in the second variation is pointwise nonnegative.
Using these facts, we argue that the convex shape must be a translated unit ball,
using the standard result that the volume of a constant-width convex body is maximized by a ball.
The second variation may vanish, so this requires an additional argument.
This implies that $Y(\omega)$ is constant in $\omega$.
This shows that $y(p)$ is independent of $p$ for $x$ close to $x_0$, and thus the set is open.

The detailed proof of Theorem~\ref{thm:semidefinite-critical-zeros}
is in Section~\ref{sec:proof-critical-zeros}.
We include an example here to illustrate the idea of using convex
bodies to show that $Y(\omega)$ is constant in $\omega$.

\begin{figure}[!t]
\centering
\colorlet{trianglecolor}{orange!85!black}
\newcommand{\angularx}[1]{2*cos(2*(#1))-cos(4*(#1))}
\newcommand{\angulary}[1]{-2*sin(2*(#1))-sin(4*(#1))}
\begin{tikzpicture}[
  scale=0.87,line cap=round,line join=round,
  every node/.style={font=\small,inner sep=2pt},
  base curve/.style={draw=trianglecolor,very thick},
  lift curve/.style={draw=violet!80!black,very thick},
  first direction/.style={teal!75!black},
  opposite direction/.style={orange!80!black}
]
  \node at (-0.30,2.54) {Base projection};
  \begin{scope}[x=0.73cm,y=0.73cm]
    \draw[base curve]
      plot[domain=0:180,samples=181,variable=\ang]
        ({\angularx{\ang}},{\angulary{\ang}});
    \draw[first direction,very thick,->] (1,0) -- (2.20,0)
      node[midway,above] {$\omega_0$};
    \draw[opposite direction,very thick,->] (1,0) -- (-0.20,0)
      node[midway,above] {$-\omega_0$};
    \fill (1,0) circle (1.5pt) node[below right] {$Y(\omega_0)=Y(-\omega_0)$};
  \end{scope}

  \node at (6.18,2.54) {Lift with unwrapped direction};
  \begin{scope}[shift={(6.12,-2.25)},
    x={(0.77cm,-0.08cm)},y={(0.44cm,0.12cm)},z={(0cm,0.61cm)}]
    \draw[black!45,->] (-3.1,-2.65,0) -- (2.77,-2.65,0)
      node[below,text=black] {$Y_1$};
    \draw[black!45,->] (-3.1,-2.65,0) -- (-3.1,2.00,0)
      node[below,text=black] {$Y_2$};
    \draw[black!45,->] (1,3.8,0) -- (1,3.8,6.65);
    \foreach \ang/\tick in {0/\omega_0,180/-\omega_0,360/\omega_0} {
      \draw[black!45] (1,3.69,{\ang*pi/180}) -- (1,3.91,{\ang*pi/180})
        node[right,text=black] {$\tick$};
    }
    \draw[black!45,densely dashed] (1,0,0) -- (1,0,{2*pi});
    \draw[lift curve]
      plot[domain=0:360,samples=361,variable=\ang]
        ({\angularx{\ang}},{\angulary{\ang}},{\ang*pi/180});
    \fill[first direction] (1,0,0) circle (2pt);
    \fill[opposite direction] (1,0,pi) circle (2pt);
    \draw[first direction,fill=white] (1,0,{2*pi}) circle (1.8pt);
  \end{scope}
\end{tikzpicture}
\par\smallskip
\begin{tikzpicture}[
  x=1.40cm,y=1.40cm,line cap=round,line join=round,
  every node/.style={font=\small,inner sep=2pt},
  deformed/.style={draw=blue!65!black,very thick},
  unit circle/.style={draw=black!45,densely dashed},
  displacement/.style={draw=trianglecolor,thick,densely dotted},
  width segment/.style={draw=black!75,thick}
]
  \newcommand{\deformedx}[2]{cos(#1)+(#2)*(\angularx{#1})}
  \newcommand{\deformedy}[2]{sin(#1)+(#2)*(\angulary{#1})}
  \foreach \offset/\eps in {-3.5/0,0/0.10,3.5/0.125} {
    \begin{scope}[shift={(\offset,0)}]
      \node at (0,1.42) {$\epsilon=\eps$};
      \draw[black!16] (-1.29,0) -- (1.29,0);
      \draw[black!16] (0,-1.19) -- (0,1.19);
      \draw[unit circle] (0,0) circle[radius=1];
      \draw[displacement]
        plot[domain=0:180,samples=121,variable=\ang]
          ({\eps*(\angularx{\ang})},{\eps*(\angulary{\ang})});
      \coordinate (first end) at ({\deformedx{36}{\eps}},{\deformedy{36}{\eps}});
      \coordinate (second end) at ({\deformedx{216}{\eps}},{\deformedy{216}{\eps}});
      \coordinate (segment center) at
        ({\eps*(\angularx{36})},{\eps*(\angulary{36})});
      \draw[width segment] (first end) -- (second end);
      \draw[deformed]
        plot[domain=0:360,samples=241,variable=\ang]
          ({\deformedx{\ang}{\eps}},{\deformedy{\ang}{\eps}});
      \foreach \endpoint in {first end,second end}
        \filldraw[fill=blue!65!black,draw=white] (\endpoint) circle (1.7pt);
      \filldraw[fill=trianglecolor,draw=white] (segment center) circle (1.7pt);
    \end{scope}
  }
\end{tikzpicture}
\caption{\textbf{Top.} The base projection $Y$ (orange) and its lift
(violet), with the direction circle unwrapped once. The directions
$\omega_0=(1,0)$ and $-\omega_0$ give the same base
point. \textbf{Bottom.} $X_\epsilon$ (solid blue), the unit circle
(dashed gray), and $\epsilon Y$ (dotted orange). The marked segment
has length $2$ and midpoint $\epsilon Y(\omega)$.}
\label{fig:angular-projection-example}
\end{figure}
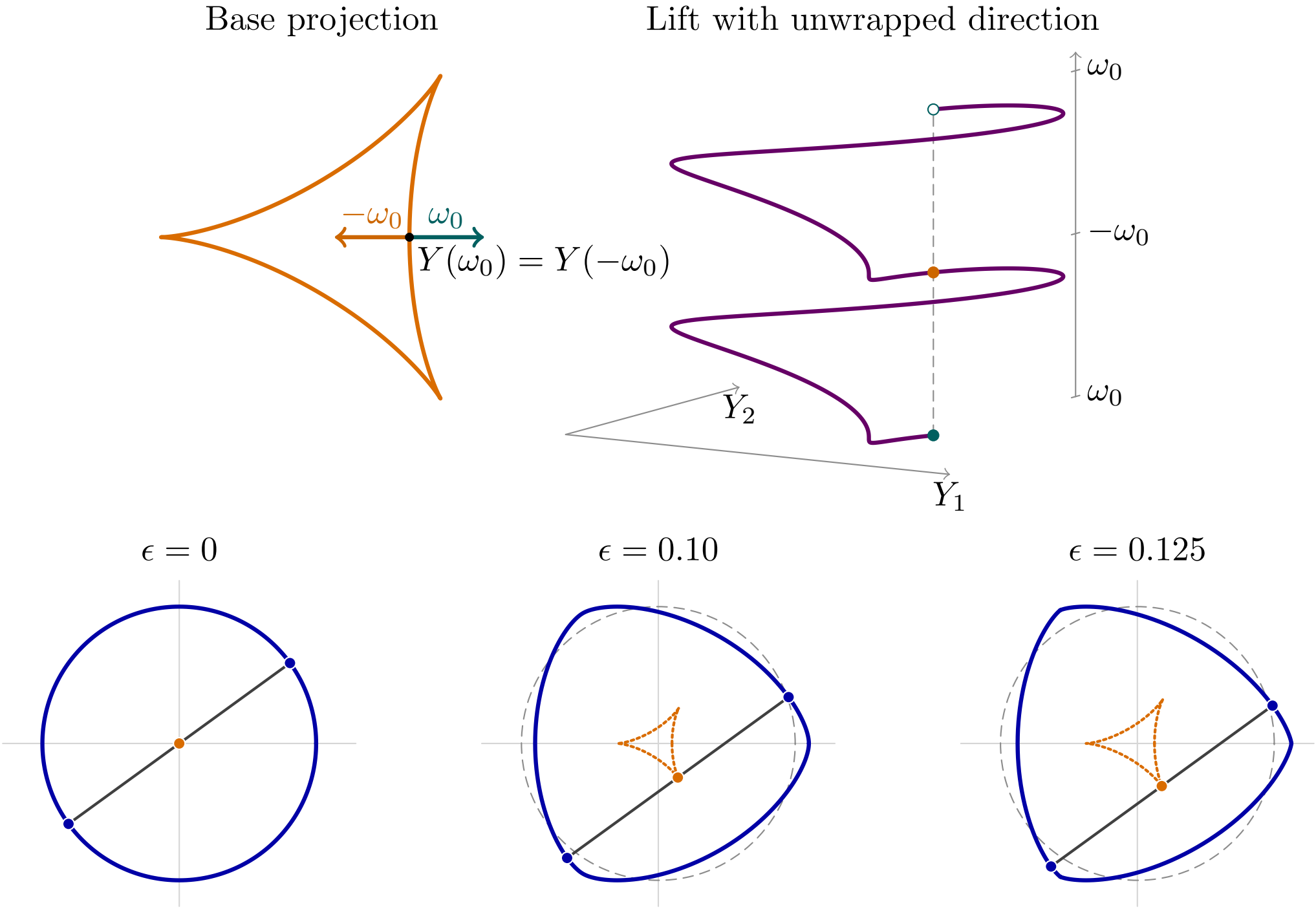

\begin{example}[A constant-width deformation of the circle]
\label{ex:angular-projection}
For $\omega=(\omega_1,\omega_2)\in\mathbb S^1$, take
$f(\omega)=4\omega_1^3-3\omega_1$. By
\eqref{eq:angular-Y-decomposition}, $Y=f\omega+\nabla_{\mathbb S^1}f$.
The upper left panel of Figure~\ref{fig:angular-projection-example} plots the base point
on the manifold.
Specifically, $Y(\omega)=Y(-\omega)$, as happens when the lens data agree.
Thus $Y$ is a double cover of the three-cusped hypocycloid.
The upper right panel shows the lift $\omega\mapsto(Y(\omega),\omega)$,
which is smooth at the cusps.
The lower panels of Figure~\ref{fig:angular-projection-example} plot
\[
X_\epsilon(\omega)=\omega+\epsilon Y(\omega)
=\bigl(1+\epsilon f(\omega)\bigr)\omega
+\epsilon\nabla_{\mathbb S^1}f(\omega).
\]
The support function
$1+\epsilon f$ sums to $2$ at opposite normals, so $X_\epsilon$ has
constant width $2$. Since $\nabla_{\mathbb S^1}^2f=-9f\,\mathrm{Id}$,
the differential is $d_\omega X_\epsilon=(1-8\epsilon f(\omega))\,\mathrm{Id}$
on $T_\omega\mathbb S^1$. At $\epsilon=1/8$, the coefficient first
vanishes at the three directions where $f(\omega)=1$. The curve
remains convex, and the normal parametrization is singular at those
directions.
\end{example}

\subsection{History and related literatures}
\label{subsec:history}

Lassas and Saksala introduced the distance difference functions
\[
D_x(z_1,z_2)=d_g(x,z_1)-d_g(x,z_2)
\]
for sources $x$ in an unknown region of a closed Riemannian manifold
and observation points $z_1,z_2$ in the known exterior. Each $D_x$
compares two observations of a single source in the same metric,
so subtracting the two arrival times cancels its unknown emission
time. In our distance difference $R(x,y,p)=d_2(y,p)-d_1(x,p)$, the two
interior points $x\in M_1^\circ$ and $y\in M_2^\circ$ are fixed, and
a single observation point $p$ varies on their identified boundary $\Sigma$.
Lassas and Saksala showed that the collection of
the $D_x$, together with the metric on a smooth exterior with
nonempty interior, determines the ambient manifold up to
isometry~\cite[Theorem~1.3]{LassasSaksala2019}. De Hoop and Saksala
proved a corresponding result with both observation points on the
boundary under a visibility condition~\cite{deHoopSaksala2019}.
Ivanov subsequently proved uniqueness from the boundary distance
difference representation for complete Riemannian manifolds with
boundary~\cite{Ivanov2022}.

Katsuda, Kurylev, and Lassas proved stable reconstruction under a
priori geometric bounds from the \emph{boundary distance
representation} $\{r_x:x\in M\}$, where $r_x(p)=d_g(x,p)$ for
$p\in\Sigma$. The collection includes profiles based at both interior
and boundary points~\cite{KatsudaKurylevLassas2007}. Pavlechko and
Saksala showed that profiles restricted to a nonempty open subset of
the boundary suffice for uniqueness when the boundary is strictly
convex~\cite{PavlechkoSaksala2022}. De Hoop, Ilmavirta, Lassas, and
Saksala studied the Finsler analogue and obtained full recovery
for fiberwise real analytic
metrics~\cite{deHoopIlmavirtaLassasSaksalaFinsler2023}.

De Hoop, Ilmavirta, Lassas, and Saksala showed that boundary arrival
data for a discrete set of interior sources on a simple manifold $(M,g)$
determine the distance $d_g(x,y)$ between any two source locations and
their profile difference~\cite[Theorem~2]{deHoopIlmavirtaLassasSaksalaSources2023}
\[
(r_y-r_x)(p)=d_g(y,p)-d_g(x,p),\qquad p\in\Sigma.
\]
Their difference uses a single metric $g$. Our
$R(x,y,p)=d_2(y,p)-d_1(x,p)$ uses the metrics $g_1$ and $g_2$ on the
two manifolds with identified boundary.

Michel conjectured that the boundary-to-boundary distance function
determines a compact simple Riemannian manifold up to a boundary-fixing
isometry~\cite{Michel1981}. Croke proved boundary rigidity for
nonpositively curved disks~\cite{Croke1990}, and Pestov and Uhlmann
settled the conjecture for simple surfaces~\cite{PestovUhlmann2005}.

In dimensions $n\geq 3$, the general conjecture remains open. Known
cases include simple metrics in a fixed conformal
class~\cite{Mukhometov1981}, pairs of real-analytic simple metrics
on a real-analytic manifold with real-analytic
boundary~\cite[Theorem~2.2]{LassasSharafutdinovUhlmann2003}, and metrics
close to Euclidean or negatively curved symmetric
metrics~\cite{BuragoIvanov2010,BuragoIvanov2013,Ruan2025}. Croke,
Dairbekov, and Sharafutdinov proved local uniqueness in the space of
metrics under a quantitative curvature
condition~\cite[Theorem~1.1]{CrokeDairbekovSharafutdinov2000}.
Stefanov and Uhlmann proved local uniqueness and stability near
generic simple metrics and global uniqueness for an open dense set
of pairs of simple metrics~\cite{StefanovUhlmann2005}.

Stefanov, Uhlmann, and Vasy proved local boundary rigidity near a
strictly convex boundary point and global lens rigidity under a
strictly convex foliation~\cite[Theorems~1.1 and~1.3]{StefanovUhlmannVasy2021}.
We will also use their local result in the proof of Theorem~\ref{thm:semidefinite-critical-zeros}.
Simple manifolds satisfying the foliation condition include those
with everywhere nonpositive sectional curvature, everywhere
nonnegative sectional curvature, or no focal
points~\cite[Corollary~1.2]{StefanovUhlmannVasy2021}.
Recent independent constructions show that simplicity alone does not
guarantee the convexity needed for this approach. In every dimension
$n\geq 3$, Amar constructs examples that rule out strictly convex
foliations even when an exceptional set of empty interior is
allowed~\cite{Amar2026}. Lam constructs a simple
five-dimensional ball containing a closed minimal surface, which
obstructs a smooth strictly convex function~\cite{Lam2026}. Jia posted
an independent construction using a geodesic network~\cite{Jia2026}. On
MathOverflow, Petrunin adapts a construction of Korshunov to give a
simple four-dimensional ball with a geodesic net. The net also
obstructs a smooth strictly convex function~\cite{Petrunin2026}.
For further results on boundary rigidity, see
\cite[Chapter~11]{PaternainSaloUhlmann2023}.


\section*{AI usage}
The idea of using the semidefiniteness of the boundary Hessian is suggested
by GPT-6.2 while discussing about some other topics.
GPT-6.2 also provided the main approach in this paper.
The author subsequently modified and simplified them. For
Theorem~\ref{thm:semidefinite-critical-zeros}, GPT-6.2 originally proposed
using a spherical form of the Aleksandrov--Fenchel inequality. The author
suggested exploring an isoperimetric approach. The final argument, based
on volume variation for convex bodies of constant width and the
Brunn--Minkowski inequality, emerged from subsequent discussions between
the author and GPT-6.2.

\section{Preliminaries}
\label{sec:preliminaries}
We collect basic facts about simple manifolds, distance difference
functions, and lens data used in the two proofs.

\subsection{Properties of the distance difference function}
\label{subsec:distance-difference-properties}

Let $R$ be the distance difference function \eqref{eq:distance-difference}.
It is smooth on $M_1^\circ\times M_2^\circ\times\Sigma$ because distance
on a simple manifold is smooth away from the diagonal. For a Riemannian
manifold $(M,g)$, write $g^*$ for the dual metric on $T^*M$. Denote the
unit cotangent sphere at $z$ by $S_z^*M$ and the unit cotangent bundle
by $S^*M$.

For $z\in M_i^\circ$ and $p\in\Sigma$, orient the unit-speed geodesic in
$M_i$ from $p$ to $z$. Let $\xi_i(z,p)\in T_p^*\Sigma$ be the tangential
restriction of its initial unit covector, and let $\eta_i(z,p)\in S_z^*M_i$
be its terminal unit covector.
By first variation,
$d_z d_i(z,p)=\eta_i(z,p)$ and $d_p d_i(z,p)=-\xi_i(z,p)$, where the
second differential is taken along $\Sigma$. Thus
\begin{equation}
\label{eq:distance-difference-differentials}
\begin{aligned}
d_xR(x,y,p)&=-\eta_1(x,p),\qquad
d_yR(x,y,p)&=\eta_2(y,p),\\
d_pR(x,y,p)&=\xi_1(x,p)-\xi_2(y,p).
\end{aligned}
\end{equation}
In particular, the interior differentials have unit cotangent norm in
their respective metrics. When the induced boundary metrics agree, the
condition $d_pR=0$ says that the rays have the same incoming covector in
tangential coordinates. At a critical zero, their travel times
$d_1(x,p)$ and $d_2(y,p)$ also agree.

\begin{lemma}[Boundary parametrization of the unit cosphere]
\label{lem:boundary-cosphere}
Let $(M,g)$ be simple and fix $z\in M^\circ$. The map
\[
\Sigma \longrightarrow S_z^*M,\qquad
p\longmapsto d_z d_g(z,p)
\]
is a diffeomorphism.
\end{lemma}

\begin{proof}
The map is smooth by smoothness of the distance away from the diagonal.
By first variation, $d_z d_g(z,p)$ is the terminal unit covector of the
geodesic from $p$ to $z$. Given $\eta\in S_z^*M$, follow the geodesic
with initial velocity $\eta^\sharp$ at $z$ backward to its first boundary
point, where $\eta^\sharp$ is the $g$-dual vector to $\eta$. Nontrapping
gives a finite exit time, and uniqueness of the
geodesic from the exit point to $z$ shows that this construction is the
inverse. Strict convexity makes the boundary hit transverse, so its
time and location depend smoothly on $\eta$.
\end{proof}

\begin{lemma}[Distance from boundary profiles]
\label{lem:distance-from-boundary-profiles}
If $(M,g)$ is simple, then for all $z,w\in M$,
\begin{equation}
\label{eq:distance-from-boundary-profiles}
d_g(z,w)=\max_{p\in\Sigma}\bigl|d_g(z,p)-d_g(w,p)\bigr|.
\end{equation}
\end{lemma}

\begin{proof}
The triangle inequality bounds the right-hand side by $d_g(z,w)$.
For distinct $z,w$, extend the geodesic from $z$ through $w$ to its
forward boundary endpoint $p$, taking $p=w$ if $w$ is already on the
boundary. The extended geodesic is minimizing by simplicity, so
$d_g(z,p)=d_g(z,w)+d_g(w,p)$. The boundary point $p$ therefore realizes
equality. When $z=w$, both sides are zero.
\end{proof}

\subsection{Lens data and boundary distance}
\label{subsec:lens-data}

The boundary distance function determines the induced boundary metric.
For $u\in T_p\Sigma$, choose a smooth curve $c$ in $\Sigma$ with
$c(0)=p$ and $\dot c(0)=u$. The first-order behavior of distance along
$c$ gives
\[
g_p(u,u)=\lim_{t\to 0}\frac{d_g(p,c(t))^2}{t^2}.
\]

The restriction of an inward-pointing unit covector at $p\in\Sigma$
to $T_p\Sigma$ determines the full covector uniquely. Its
tangential restriction ranges over the open unit coball of the induced
boundary metric. The outward-pointing unit covectors admit the same
description, using the outward normal component.

\begin{definition}[Lens data in tangential coordinates]
\label{def:tangential-lens-data}
On a simple manifold $(M,g)$, launch the unit-speed geodesic from
$p\in\Sigma$ with inward unit covector whose tangential restriction
is $\xi$. Let $q$ be its first exit point, $\zeta\in T_q^*\Sigma$
the tangential restriction of its exit covector, and $\ell$ its travel
time. The \emph{lens data} are the map
\[
\mathcal L_g(p,\xi)=(q,\zeta,\ell)
\]
on the open unit coball bundle of $\Sigma$.
The domain of $\mathcal L_g$, viewed inside $T^*\Sigma$, is part of the
data and determines the induced boundary metric.
\end{definition}

\begin{proposition}[{\cite[Section~3.2]{Guillarmou2017}, \cite[Section~1]{StefanovUhlmannVasy2021}}]
\label{prop:lens-boundary-distance}
On a simple manifold, the boundary distance function and the lens
data determine each other.
\end{proposition}

\subsection{Local metric recovery}
\label{subsec:local-metric-recovery}

\begin{proposition}[Stefanov--Uhlmann--Vasy {\cite[Theorem~1.1(i)]{StefanovUhlmannVasy2021}}]
\label{prop:local-boundary-rigidity}
Let $g$ and $\widetilde g$ be smooth metrics on an $n$-dimensional
manifold with boundary, where $n\geq 3$. Suppose the boundary is strictly
convex at $p$ for both metrics. If the two boundary distance functions
agree on $U\times U$ for some boundary neighborhood $U$ of $p$, then
there is an isometry between neighborhoods of $p$ for the two metrics
that fixes the boundary pointwise.
\end{proposition}

If the simple manifolds $(M_i,g_i)$, $i=1,2$, have the same boundary
distance function under the identification of $\Sigma$, then there is
an isometry between boundary collars extending that identification. Apply
Proposition~\ref{prop:local-boundary-rigidity} in common collar charts.
For sufficiently close endpoint pairs near a boundary point, the
minimizing geodesics stay inside these charts, so the local distances
agree with the original ones. The local boundary-fixing isometries
identify the inward unit normal geodesics with the same boundary point
and normal distance. They thus agree in boundary normal coordinates on
overlaps and give the collar isometry.

\section{Proof of Theorem~\ref{thm:no-nondegenerate-saddles}}
\label{sec:proof-no-saddle}

We first prove the implication \textup{(ii)} $\Rightarrow$ \textup{(i)} in
Theorem~\ref{thm:no-nondegenerate-saddles}.

\subsection{The boundary Hessian along a matched geodesic}
\label{subsec:matched-geodesic-hessian}

\begin{figure}[htbp]
\centering
\begin{tikzpicture}[
  x=1cm,y=1cm,line cap=round,line join=round,
  outline/.style={draw=black!70,thick},
  ray/.style={draw=blue!65!black,very thick},
  every node/.style={font=\small,inner sep=2pt}
]
  \begin{scope}
    \coordinate (p1) at (1.4,0.40);
    \coordinate (x1) at (2.13,1.57);
    \draw[outline,fill=black!3] (p1)
      .. controls (0.68,0.40) and (0.15,0.50) .. (0.13,1.17)
      .. controls (0.11,1.93) and (0.60,2.57) .. (1.47,2.67)
      .. controls (2.47,2.81) and (3.40,2.51) .. (3.60,1.74)
      .. controls (3.79,1.06) and (3.44,0.58) .. (2.84,0.45)
      .. controls (2.27,0.31) and (1.94,0.40) .. cycle;
    \draw[ray,->] (p1)
      .. controls (1.59,0.74) and (1.83,1.25) .. (x1);
    \draw[black!70,->] (p1) -- ++(0.72,0) node[below] {$\xi$};
    \fill (p1) circle (1.5pt) node[below left] {$p$};
    \fill[blue!65!black] (x1) circle (1.5pt) node[above right] {$x$};
    \node at (0.89,1.95) {$M_1$};
  \end{scope}
  \begin{scope}[xshift=4.92cm]
    \coordinate (p2) at (1.4,0.40);
    \coordinate (y2) at (2.20,1.55);
    \draw[outline,fill=black!3] (p2)
      .. controls (0.74,0.40) and (0.20,0.51) .. (0.12,1.20)
      .. controls (0.03,1.94) and (0.49,2.61) .. (1.45,2.69)
      .. controls (2.38,2.77) and (3.36,2.56) .. (3.64,1.82)
      .. controls (3.90,1.16) and (3.48,0.61) .. (2.84,0.47)
      .. controls (2.29,0.35) and (1.96,0.40) .. cycle;
    \draw[ray,->] (p2)
      .. controls (1.59,0.74) and (1.91,1.38) .. (y2);
    \draw[ray,dashed,->] (y2)
      .. controls (2.48,1.72) and (2.75,1.95) .. (3.26,1.80);
    \draw[black!70,->] (p2) -- ++(0.72,0) node[below] {$\xi$};
    \fill (p2) circle (1.5pt) node[below left] {$p$};
    \fill[blue!65!black] (y2) circle (1.5pt) node[above left] {$y(s)$};
    \node at (0.89,1.95) {$M_2$};
  \end{scope}
  \begin{scope}[xshift=10.03cm]
    \coordinate (p3) at (1.13,0.40);
    \coordinate (y3) at (1.73,1.20);
    \draw[outline] (0.20,0.40) -- (3.37,0.40)
      node[below left] {$T_p\Sigma$};
    \draw[blue!65!black,densely dashed,thick] (y3) circle[radius=1];
    \draw[ray] (p3) -- node[midway,above left] {$s$} (y3);
    \fill (p3) circle (1.5pt) node[below left] {$p$};
    \fill[blue!65!black] (y3) circle (1.5pt) node[right] {$y(s)$};
    \node[anchor=south] at (1.73,2.24) {Distance sphere};
  \end{scope}
\end{tikzpicture}
\caption{The rays in $M_1$ and $M_2$ start at the identified point $p$
with the same tangential covector. The right panel shows the radius-$s$
distance sphere through $p$ in the Euclidean tangent model.}
\label{fig:matched-geodesics}
\end{figure}
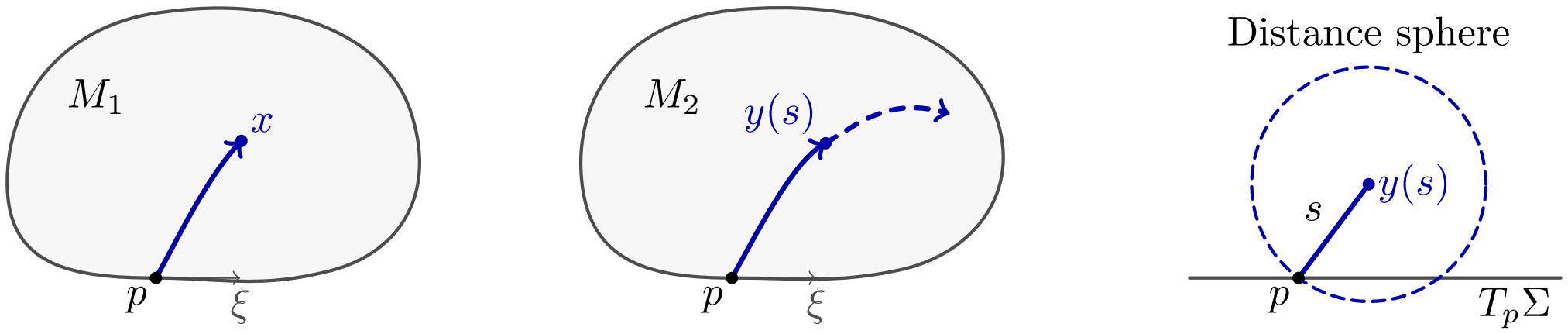

Fix $x\in M_1^\circ$ and $p\in\Sigma$, and let
$\xi=\xi_1(x,p)\in T_p^*\Sigma$ be the incoming tangential covector of
the geodesic from $p$ to $x$. This geodesic enters transversely, so
$\xi$ has norm less than one in the common induced boundary metric.
It therefore determines an inward unit covector at $p$ in $M_2$.
Let $y(s)$ be the unit-speed
geodesic with this initial covector, and let $\tau$ be its first exit
time. For $0<s<\tau$, simplicity gives $d_2(y(s),p)=s$, and the first
variation formula \eqref{eq:distance-difference-differentials} gives
\[
d_pR(x,y(s),p)=\xi_1(x,p)-\xi_2(y(s),p)=0.
\]
Thus $p$ is a critical point of $R(x,y(s),\cdot)$ throughout the interior
of the ray. See Figure~\ref{fig:matched-geodesics}.
We first fix $x$ and $p$, and analyze the boundary Hessian of $R$ at $p$ as
$s$ changes.

We compute $\operatorname{Hess}_{\Sigma,p}$ using the metric induced
on $\Sigma$. The two metrics induce the same boundary connection.

\begin{lemma}[Small-time boundary Hessian]
\label{lem:boundary-hessian-small-time}
Let $(M,g)$ be simple, and let $\gamma$ be a unit-speed geodesic
entering $M$ from $p\in\Sigma$. If $\xi$ is the tangential
restriction of its initial unit covector, then
\begin{equation}
\label{eq:boundary-hessian-small-time}
\operatorname{Hess}_{\Sigma,p}d_g(\gamma(s),\cdot)
=\frac{g|_{T_p\Sigma}-\xi\otimes\xi}{s}+O(1)
\qquad (s\downarrow 0).
\end{equation}
The remainder is locally uniform in the boundary point and inward
launch covector.
\end{lemma}

\begin{proof}
For small $s>0$ we have $d_g(\gamma(s),p)=s$, and the boundary
differential at $p$ equals $-\xi$ by first variation. The chain rule gives
\[
\operatorname{Hess}_{\Sigma,p}
  \left(\tfrac12 d_g(\gamma(s),\cdot)^2\right)
=s\,\operatorname{Hess}_{\Sigma,p}d_g(\gamma(s),\cdot)
+\xi\otimes\xi .
\]
The squared distance is smooth near $(p,p)$. Indeed, extend $g$
smoothly across the boundary near $p$ and take a convex normal
neighborhood of $p$ in the extension. Minimizing segments in $M$
between points sufficiently close to $p$ stay in this neighborhood,
since their lengths tend to zero as their endpoints approach $p$.
Their squared lengths therefore agree with the squared distance in the
extension. At $s=0$, the boundary Hessian of
$\tfrac12 d_g(p,\cdot)^2$ at $p$ is $g|_{T_p\Sigma}$, since the
ambient differential vanishes at $p$ and the ambient Hessian is $g$.
Smoothness of the squared distance and of the geodesic flow gives
an $O(s)$ remainder on the left-hand side, locally uniform in the
launch data. Dividing by $s$ gives \eqref{eq:boundary-hessian-small-time}.
\end{proof}

For the matched geodesic $y(s)$, subtracting the fixed Hessian of
$d_1(x,\cdot)$ preserves the leading term in
Lemma~\ref{lem:boundary-hessian-small-time}. This term is positive
definite because $\xi$ has norm less than one. Thus every eigenvalue
of the boundary Hessian of $R$ tends to $+\infty$ as $s\downarrow 0$.
The next lemma gives strict monotonicity along the entire ray.

\begin{lemma}[Strict decrease of the boundary Hessian]
\label{lem:boundary-hessian-monotonicity}
Let $(M,g)$ be simple and let $\gamma$ be a unit-speed geodesic
entering $M$ from $p\in\Sigma$. If $\tau$ is its first exit time,
then the derivative in $s$ of
$\operatorname{Hess}_{\Sigma,p}d_g(\gamma(s),\cdot)$ is negative
definite for every $0<s<\tau$.
\end{lemma}

\begin{proof}
Let $u\in T_p\Sigma$ be nonzero and let $q(a)$ be the geodesic for the
induced boundary metric with $q(0)=p$ and $\dot q(0)=u$. Set
$r(z,a)=d_g(z,q(a))$. For $z$ interior, first variation gives
$|d_zr|_{g^*}^2=1$. Differentiating twice in $a$ with $z$ held fixed
gives
\[
\left\langle d_zr,d_z\partial_a^2r\right\rangle_{g^*}
=-|d_z\partial_ar|_{g^*}^2.
\]
Since $q$ is a boundary geodesic, the boundary Hessian of
$d_g(\gamma(s),\cdot)$ on $(u,u)$ is $\partial_a^2r(\gamma(s),0)$.
Moreover, $\dot\gamma(s)$ is the metric dual of $d_zr(\gamma(s),0)$.
It follows that
\begin{equation}
\label{eq:boundary-hessian-monotonicity}
\begin{aligned}
\frac{d}{ds}\bigl(\operatorname{Hess}_{\Sigma,p}
    d_g(\gamma(s),\cdot)[u,u]\bigr)
&=\left.\left\langle d_zr,d_z\partial_a^2r\right\rangle_{g^*}
  \right|_{(\gamma(s),0)}\\
&=-\left.|d_z\partial_ar|_{g^*}^2\right|_{(\gamma(s),0)}<0.
\end{aligned}
\end{equation}
The strict inequality follows from Lemma~\ref{lem:boundary-cosphere}.
For fixed $z=\gamma(s)$, the differential of $q\mapsto d_zd_g(z,q)$
sends $u$ to $\left.d_z\partial_ar\right|_{(z,0)}$ and is injective.
\end{proof}

Along the matched ray, the $d_1$ contribution is independent of $s$.
Lemma~\ref{lem:boundary-hessian-monotonicity} therefore shows that the
boundary Hessian of $R(x,y(s),\cdot)$ strictly decreases as a quadratic
form. By the min--max characterization, each ordered eigenvalue
strictly decreases with respect to the induced boundary metric.

Every critical point $p$ of $R(x,y,\cdot)$ arises in this construction.
At such a point first variation gives $\xi_2(y,p)=\xi_1(x,p)$, so $y=y(s)$ for
$s=d_2(y,p)$. If the boundary Hessian is indefinite at that time,
its positive and negative eigenvalues retain their signs for small
changes of $s$. At a slightly later time all the zero eigenvalues
have become negative, so the Hessian is invertible and still
indefinite. Thus any failure of semidefiniteness at a critical point
produces a nondegenerate saddle for a nearby interior pair. This
shows that \textup{(ii)} is equivalent to excluding nondegenerate
saddles for all interior pairs.

\begin{proposition}[Focus times along matched geodesics]
\label{prop:focus-times}
Assume condition \textup{(ii)} of Theorem~\ref{thm:no-nondegenerate-saddles}.
Fix $x\in M_1^\circ$ and $p\in\Sigma$. Let $y(s)$ be the matched
unit-speed geodesic in $M_2$ from $p$ with tangential incoming covector
$\xi_1(x,p)$ and first exit time $\tau$. Exactly one of the following
holds for the boundary Hessian of $R(x,y(s),\cdot)$ at $p$.
\begin{enumerate}
\item[(a)] It is positive definite for every $s\in(0,\tau)$.
\item[(b)] It vanishes at a unique $s_*\in(0,\tau)$, is positive
definite for $s<s_*$, and is negative definite for $s>s_*$.
\end{enumerate}
In case \textup{(b)}, we call $s_*$ the \emph{focus time} and $y(s_*)$ the
\emph{focus point} for $(x,p)$.
\end{proposition}

\begin{proof}
The Hessian is positive definite for small $s$ by
Lemma~\ref{lem:boundary-hessian-small-time}. If it is nonsingular
throughout the ray, continuity gives \textup{(a)}.

Suppose it is singular at an interior time. If a positive eigenvalue
remains, that eigenvalue stays positive just after that time, while
the zero eigenvalues become negative by
Lemma~\ref{lem:boundary-hessian-monotonicity}. If a negative eigenvalue
remains, it stays negative just before that time, while the zero
eigenvalues become positive. Either case gives an indefinite Hessian
at a time when $p$ is still critical, contrary to \textup{(ii)}.
Thus the Hessian vanishes at the singular time. Strict decrease as a
quadratic form gives the signs on either side and the uniqueness
asserted in \textup{(b)}.
\end{proof}

\subsection{A common focus for a fixed interior point}
\label{subsec:common-focus}

Fix an interior point $x$ and suppose that a focus time exists for at
least one $p\in\Sigma$. The next proposition shows that every launch
point then has the same focus point. We prove
existence in Section~\ref{subsec:existence-focus-map}.

\begin{proposition}[Independence of the boundary launch point]
\label{prop:common-focus}
Assume condition \textup{(ii)} of Theorem~\ref{thm:no-nondegenerate-saddles}
and fix $x\in M_1^\circ$. Write $y(s,p)$ for the matched ray from
$p\in\Sigma$ with tangential incoming covector $\xi_1(x,p)$, and
$s_*(p)$ for its focus time when it exists. If $s_*(p_0)$ exists
for some $p_0\in\Sigma$, then $s_*(p)$ exists for every $p\in\Sigma$ and
\[
y(s_*(p),p)=y(s_*(p_0),p_0)
\qquad\text{for all }p\in\Sigma.
\]
\end{proposition}

\begin{proof}
Let $\tau(p)$ denote the first exit time of $y(s,p)$ and set
\[
U_x=\{p\in\Sigma:s_*(p)\text{ exists}\},
\qquad Y(p)=y(s_*(p),p)\quad (p\in U_x).
\]
For $p_0\in U_x$, choose $0<s_-<s_*(p_0)<s_+<\tau(p_0)$.
By Proposition~\ref{prop:focus-times}, the inequalities
\[
\operatorname{Hess}_{\Sigma,p}R(x,y(s_-,p),\cdot)>0,
\qquad
\operatorname{Hess}_{\Sigma,p}R(x,y(s_+,p),\cdot)<0
\]
hold at $p=p_0$ as inequalities of quadratic forms. By smooth
dependence of $y(s,p)$ and transversality at the first exit, we have
$s_+<\tau(p)$ and the same inequalities for $p$ near $p_0$. It follows
from Proposition~\ref{prop:focus-times} that $s_*(p)\in(s_-,s_+)$, so
$U_x$ is open. The trace of the boundary Hessian in the induced metric
vanishes at the focus time and has strictly negative derivative in $s$
by Lemma~\ref{lem:boundary-hessian-monotonicity}. The implicit function
theorem therefore gives smoothness of $s_*$ and $Y$ on $U_x$.

Fix $p_0\in U_x$ and set $y_0=Y(p_0)$ and $\ell(p)=d_2(y_0,p)$.
Let $\nabla^\Sigma$ denote the covariant derivative of the induced
metric. The focus conditions and \eqref{eq:distance-difference-differentials}
give
\begin{align*}
\xi_1(x,p_0)-\xi_2(y_0,p_0)&=0,\\
\left.\nabla^\Sigma\bigl(\xi_1(x,\cdot)-\xi_2(y_0,\cdot)\bigr)\right|_{p_0}
&=\operatorname{Hess}_{\Sigma,p_0}R(x,y_0,\cdot)=0.
\end{align*}
Let $\widetilde y(s,p)$ be the ray in $M_2$ launched from $p$ with
tangential covector $\xi_2(y_0,p)$. Set $Z(p)=y(\ell(p),p)$ for $p$
near $p_0$. The time $\ell(p)$ is before the first exit of both rays
for $p$ near $p_0$, since it is before their common first exit at $p_0$.
The two input maps $p\mapsto(p,\xi_1(x,p),\ell(p))$ and
$p\mapsto(p,\xi_2(y_0,p),\ell(p))$ have the same value and differential
at $p_0$ by the displayed identities. Composing with the smooth map
from launch data and time to the endpoint shows that $Z(p)$ and
$\widetilde y(\ell(p),p)=y_0$ agree to first order at $p_0$. Thus
\[
Z(p_0)=y_0,\qquad dZ_{p_0}=0.
\]
Figure~\ref{fig:focus-ray-comparison} shows the two rays evaluated at
the common time $\ell(p)$.

\begin{figure}[htbp]
\centering
\begin{tikzpicture}[
  x=1cm,y=1cm,line cap=round,line join=round,
  outline/.style={draw=black!70,thick,fill=black!3},
  base ray/.style={draw=black!65,thick,->},
  matched ray/.style={draw=blue!65!black,very thick,->},
  comparison ray/.style={draw=teal!60!black,very thick,dashed,->},
  every node/.style={font=\small,inner sep=2pt}
]
  \begin{scope}
    \coordinate (sourcebase) at (1.04,0.42);
    \coordinate (sourcenear) at (1.46,0.42);
    \coordinate (source) at (2.10,2.16);
    \draw[outline] (0.58,0.42) -- (3.55,0.42)
      .. controls (4.03,0.42) and (4.37,0.83) .. (4.35,1.45)
      .. controls (4.34,2.35) and (3.60,2.82) .. (2.63,2.88)
      .. controls (1.63,2.95) and (0.56,2.73) .. (0.22,1.97)
      .. controls (-0.16,1.13) and (0.03,0.42) .. cycle;
    \draw[base ray] (sourcebase)
      .. controls (1.20,0.98) and (1.52,1.78) .. (source);
    \draw[matched ray] (sourcenear)
      .. controls (1.60,0.98) and (1.83,1.79) .. (source);
    \fill (sourcebase) circle (1.5pt) node[below] {$p_0$};
    \fill (sourcenear) circle (1.5pt) node[below] {$p$};
    \fill (source) circle (1.5pt) node[above] {$x$};
    \node at (0.88,2.18) {$M_1$};
  \end{scope}
  \begin{scope}[xshift=5.65cm]
    \coordinate (targetbase) at (1.04,0.42);
    \coordinate (targetnear) at (1.46,0.42);
    \coordinate (fixedfocus) at (2.01,2.06);
    \coordinate (comparepoint) at (2.26,2.12);
    \draw[outline] (0.58,0.42) -- (3.55,0.42)
      .. controls (4.12,0.42) and (4.40,0.88) .. (4.39,1.51)
      .. controls (4.38,2.35) and (3.62,2.84) .. (2.64,2.88)
      .. controls (1.60,2.93) and (0.67,2.77) .. (0.26,2.02)
      .. controls (-0.18,1.22) and (0.02,0.42) .. cycle;
    \draw[base ray] (targetbase)
      .. controls (1.17,0.99) and (1.45,1.74) .. (fixedfocus);
    \draw[comparison ray] (targetnear)
      .. controls (1.58,0.99) and (1.76,1.79) .. (fixedfocus);
    \draw[matched ray] (targetnear)
      .. controls (1.60,0.99) and (1.90,1.78) .. (comparepoint);
    \fill (targetbase) circle (1.5pt) node[below] {$p_0$};
    \fill (targetnear) circle (1.5pt) node[below] {$p$};
    \fill (fixedfocus) circle (1.5pt) node[above left] {$y_0$};
    \fill[blue!65!black] (comparepoint) circle (1.5pt)
      node[above right] {$y(\ell(p),p)$};
    \node at (0.88,2.18) {$M_2$};
  \end{scope}
\end{tikzpicture}
\caption{At time $\ell(p)=d_2(y_0,p)$, the dashed target ray
$\widetilde y(s,p)$ reaches $y_0$, and the solid blue target ray
$y(s,p)$ reaches $Z(p)=y(\ell(p),p)$. Their endpoints agree to first
order at $p_0$.}
\label{fig:focus-ray-comparison}
\end{figure}
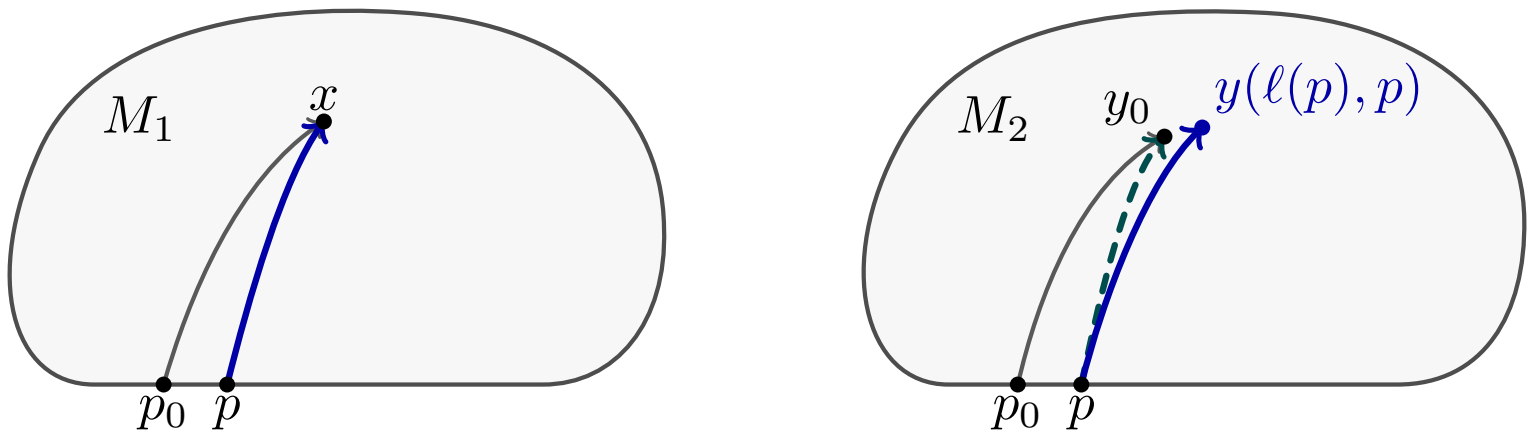

Set $s_0=s_*(p_0)=\ell(p_0)$ and fix $u\in T_{p_0}\Sigma$.
Since $Y(p_0)=Z(p_0)=y_0$, both differentials take values in
$T_{y_0}M_2$. Differentiating $Y(p)=y(s_*(p),p)$ and
$Z(p)=y(\ell(p),p)$ gives
\[
\begin{aligned}
dY_{p_0}[u]
&=d_p y(s_0,p_0)[u]+\partial_s y(s_0,p_0)\,(ds_*)_{p_0}[u],\\
dZ_{p_0}[u]
&=d_p y(s_0,p_0)[u]+\partial_s y(s_0,p_0)\,d\ell_{p_0}[u].
\end{aligned}
\]
Here $d_p y(s_0,p_0)[u]$ differentiates $p\mapsto y(s_0,p)$ with
the time $s_0$ held fixed. Since $dZ_{p_0}=0$ and $u$ was arbitrary, we obtain
\begin{equation}
\label{eq:focus-map-differential}
dY_{p_0}
=\partial_s y(s_0,p_0)\,d(s_*-\ell)_{p_0}.
\end{equation}
As $p_0$ was arbitrary, for every $p\in U_x$ we have
\[
\operatorname{rank}dY_p\leq 1,
\qquad \operatorname{im}dY_p
\subseteq \mathbb R\,\partial_s y(s_*(p),p).
\]

If $\operatorname{rank}dY_{p_1}=1$ for some $p_1\in U_x$, the rank is
one on a neighborhood $V\subset U_x$ of $p_1$. By the constant rank
theorem, we can take $V$ so that $Y(V)$ is a curve and, for $z=Y(p_1)$,
\[
\dim\bigl(Y^{-1}(z)\cap V\bigr)=n-2\geq 1 .
\]
For each $p\in Y^{-1}(z)\cap V$, the rank and
\eqref{eq:focus-map-differential} give
\[
\mathbb R\,\partial_s y(s_*(p),p)=\operatorname{im}dY_p=T_zY(V).
\]
The two unit vectors in $T_zY(V)$ each determine a geodesic with a
unique backward boundary entry. Hence $Y^{-1}(z)\cap V$ contains at
most two points, contradicting its dimension. Figure~\ref{fig:focus-rank-obstruction}
illustrates this obstruction. Thus $dY_p=0$ for every $p\in U_x$.

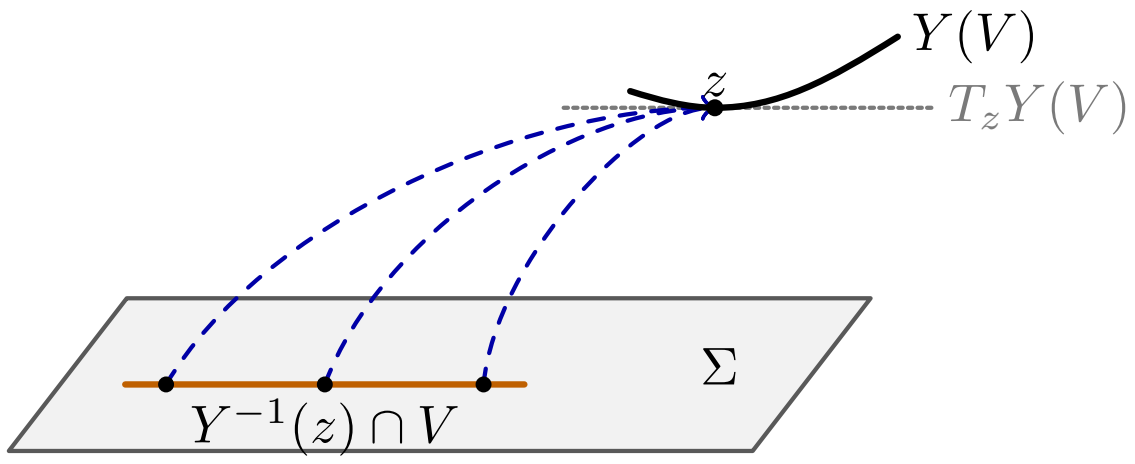
\begin{figure}[htbp]
\centering
\begin{tikzpicture}[
  x=1cm,y=1cm,line cap=round,line join=round,
  every node/.style={font=\small,inner sep=2pt}
]
  \coordinate (entrya) at (1.39,0.72);
  \coordinate (entryb) at (2.44,0.72);
  \coordinate (entryc) at (3.49,0.72);
  \coordinate (contact) at (5.02,2.55);
  \draw[draw=black!65,fill=black!5,thick]
    (0.35,0.28) -- (5.27,0.28) -- (6.05,1.29) -- (1.13,1.29) -- cycle;
  \node at (5.05,0.84) {$\Sigma$};
  \draw[orange!75!black,very thick] (1.12,0.72) -- (3.76,0.72);
  \node[below] at (2.44,0.70) {$Y^{-1}(z)\cap V$};
  \draw[black!52,densely dotted,thick] (4.02,2.55) -- (6.48,2.55)
    node[right] {$T_z Y(V)$};
  \draw[blue!65!black,thick,dashed,->] (entrya)
    .. controls (2.02,1.78) and (3.72,2.55) .. (contact);
  \draw[blue!65!black,thick,dashed,->] (entryb)
    .. controls (2.81,1.71) and (4.07,2.55) .. (contact);
  \draw[blue!65!black,thick,dashed,->] (entryc)
    .. controls (3.57,1.54) and (4.51,2.55) .. (contact);
  \draw[black,very thick] (4.46,2.66)
    .. controls (4.65,2.60) and (4.84,2.55) .. (contact)
    .. controls (5.44,2.55) and (5.77,2.73) .. (6.23,3.02)
    node[right] {$Y(V)$};
  \fill (entrya) circle (1.5pt);
  \fill (entryb) circle (1.5pt);
  \fill (entryc) circle (1.5pt);
  \fill (contact) circle (1.6pt) node[above] {$z$};
\end{tikzpicture}
\caption{In the hypothetical rank-one case, the local fiber over $z$
has dimension $n-2$. All rays from this fiber reach $z$ tangent to
the same line. Geodesic uniqueness allows at most two boundary entries
with that terminal tangent line.}
\label{fig:focus-rank-obstruction}
\end{figure}

For $y_0=Y(p_0)$, set $C=\{p\in U_x:Y(p)=y_0\}$. We have $p_0\in C$,
and $C$ is open in $\Sigma$ because $U_x$ is open and $Y$ is locally
constant. If $p_j\in C$ and $p_j\to p\in\Sigma$, smoothness at the
fixed pair $(x,y_0)$ gives
\[
d_pR(x,y_0,p)=0,
\qquad
\operatorname{Hess}_{\Sigma,p}R(x,y_0,\cdot)=0.
\]
The first identity gives $\xi_1(x,p)=\xi_2(y_0,p)$ and hence
$y(\ell(p),p)=y_0$. The second gives $s_*(p)=\ell(p)$, so $p\in C$.
Thus $C$ is closed in $\Sigma$. The boundary of a simple manifold is
diffeomorphic to a sphere and hence connected, so
$C=U_x=\Sigma$ and $Y(p)=y_0$ for every $p\in\Sigma$.
\end{proof}

We denote this common focus point by $F(x)$ whenever it exists.

\subsection{Existence of the focus map}
\label{subsec:existence-focus-map}

We first find a focus for each $x$ near the boundary by taking $p$ to
be its footpoint in inward normal coordinates.

\begin{proposition}[Existence of a focus near the boundary]
\label{prop:focus-near-boundary}
Assume condition \textup{(ii)} of Theorem~\ref{thm:no-nondegenerate-saddles}.
Let $x_p(t)$ and $y_p(s)$ be the inward unit normal
geodesics from $p\in\Sigma$ in $M_1$ and $M_2$, respectively. There is
$\varepsilon>0$ such that for all $p\in\Sigma$ and $0<t<\varepsilon$,
the focus time $s_*=s_*(x_p(t),p)$ exists and satisfies
\begin{equation}
\label{eq:normal-focus-time-bounds}
\frac{t}{2}<s_*<2t,\qquad F(x_p(t))=y_p(s_*).
\end{equation}
\end{proposition}

\begin{proof}
Take $t>0$ small enough that $x_p(t)$ and $y_p(2t)$ lie in their
respective inward normal collars for all $p\in\Sigma$. Then
$\xi_1(x_p(t),p)=0$, so $y_p(s)$ is the matched ray for $(x_p(t),p)$.
Applying
Lemma~\ref{lem:boundary-hessian-small-time} to each normal ray and
using the agreement of the induced boundary metrics gives
\[
\operatorname{Hess}_{\Sigma,p}R(x_p(t),y_p(s),\cdot)
=\left(\frac{1}{s}-\frac{1}{t}\right)g_1|_{T_p\Sigma}+O(1)
\qquad (s,t\downarrow0).
\]
The remainder is uniform in $p$ by the local uniformity in the lemma
and compactness of $\Sigma$. At $s=t/2$ the coefficient of the
boundary metric is $1/t$, and at $s=2t$ it is $-1/(2t)$. Thus the
Hessian is positive definite at $t/2$ and negative definite at $2t$
for all sufficiently small $t$, uniformly in $p$.
Proposition~\ref{prop:focus-times} then gives a focus time between
these two times, and Proposition~\ref{prop:common-focus} gives
\eqref{eq:normal-focus-time-bounds}.
\end{proof}

The inward normal coordinates cover a collar. Thus
Proposition~\ref{prop:focus-near-boundary} gives a nonempty domain
from which to continue the common focus map.

\begin{proposition}[Global existence of the focus map]
\label{prop:global-focus-map}
Assume condition \textup{(ii)} of Theorem~\ref{thm:no-nondegenerate-saddles}.
Every $x\in M_1^\circ$ has a common focus $F(x)\in M_2^\circ$, and the
resulting map $F\colon M_1^\circ\to M_2^\circ$ is smooth.
\end{proposition}

\begin{proof}
Set $U=\{x\in M_1^\circ:(x,p)\text{ has a focus for some }p\in\Sigma\}$.
The collar lies in $U$, and Proposition~\ref{prop:common-focus} defines
$F$ on $U$.

Fix $x\in U$ and $p\in\Sigma$. For $x'$ near $x$, write $y_{x'}(s)$
for the ray launched from this same $p$ with tangential covector
$\xi_1(x',p)$. Choose interior times $s_-<s_*(x,p)<s_+$ on the ray
$y_x$. Smooth dependence on the launch covector and transversality at
the exit ensure that $s_-$ and $s_+$ remain interior for $x'$ near $x$.
The boundary Hessians of $R(x',y_{x'}(s_\pm),\cdot)$ at $p$ retain their
definite signs. Thus $s_*(x',p)\in(s_-,s_+)$ by
Proposition~\ref{prop:focus-times}, proving that $U$ is open.
For this fixed $p$, the trace of the boundary Hessian has strictly
negative derivative in $s$ by Lemma~\ref{lem:boundary-hessian-monotonicity}.
The implicit function theorem applied to its vanishing gives a smooth
focus time $s_*(x',p)$ and therefore a smooth map
$F(x')=y_{x'}(s_*(x',p))$ near $x$.

To show relative closedness, let $x_j\in U$ converge to
$x\in M_1^\circ$. By compactness of $M_2$, a subsequence of
$y_j=F(x_j)$ converges to some $y\in M_2$. If $y$ belongs to $\Sigma$,
fix $p=y$. By Proposition~\ref{prop:common-focus}, each $y_j$ is the
focus from $p$ for $x_j$. Its travel time is
$s_j=d_2(y_j,p)\to0$, and its tangential launch covector is
$\xi_1(x_j,p)\to\xi_1(x,p)$. Lemma~\ref{lem:boundary-hessian-small-time}
then gives
\[
s_j\,\operatorname{Hess}_{\Sigma,p}d_2(y_j,\cdot)
\longrightarrow
g_2|_{T_p\Sigma}-\xi_1(x,p)\otimes\xi_1(x,p).
\]
The limit is positive definite because $\xi_1(x,p)$ has norm less
than one. At the focus $y_j$, however,
\[
s_j\,\operatorname{Hess}_{\Sigma,p}d_2(y_j,\cdot)
=s_j\,\operatorname{Hess}_{\Sigma,p}d_1(x_j,\cdot)
\longrightarrow 0,
\]
since $x$ is interior. This proves that $y\in M_2^\circ$.

For each $p\in\Sigma$, smoothness at the limiting pair $(x,y)$ gives
\[
d_pR(x,y,p)=0,\qquad
\operatorname{Hess}_{\Sigma,p}R(x,y,\cdot)=0.
\]
The first equation places $y$ on the matched ray for $(x,p)$ and
the second makes it a focus. Hence $x\in U$, so $U$ is closed relative
to $M_1^\circ$. Since $M_1^\circ$ is connected, $U=M_1^\circ$.
This gives the smooth map $F\colon M_1^\circ\to M_2^\circ$.
\end{proof}

\subsection{Proof of Theorem~\ref{thm:no-nondegenerate-saddles}}
\label{subsec:focus-map-isometry}

We are now ready to complete the proof of Theorem~\ref{thm:no-nondegenerate-saddles}.
\begin{proof}[Proof of Theorem~\ref{thm:no-nondegenerate-saddles}]
\textbf{(ii) $\Rightarrow$ (i).}
By Proposition~\ref{prop:global-focus-map}, for every $x\in M_1^\circ$
the common focus $F(x)$ satisfies $d_pR(x,F(x),p)=0$ for all
$p\in\Sigma$. Since $\Sigma$ is connected, there is a function $c$ such
that
\begin{equation}
\label{eq:focus-profile-shift}
d_2(F(x),p)=d_1(x,p)+c(x)\qquad(p\in\Sigma).
\end{equation}
Fixing any $p$ in this identity shows that $c$ is smooth on
$M_1^\circ$. Differentiating in $x$ and applying first variation gives
\[
(dF_x)^*\eta_2(F(x),p)=\eta_1(x,p)+dc_x .
\]
By Lemma~\ref{lem:boundary-cosphere}, as $p$ ranges over $\Sigma$,
the covectors $\eta_2(F(x),p)$ and $\eta_1(x,p)$ range over their
respective unit cospheres. Thus
\begin{equation}
\label{eq:focus-translated-cosphere}
(dF_x)^*\bigl(S_{F(x)}^*M_2\bigr)=S_x^*M_1+dc_x .
\end{equation}
The left-hand side is centrally symmetric about zero, and the
right-hand side is centrally symmetric about $dc_x$. Composing the
two symmetries gives a translation by $2dc_x$ preserving this
bounded set, so $dc_x=0$. Equality of the unit cospheres in
\eqref{eq:focus-translated-cosphere} then gives
$|(dF_x)^*\alpha|_{g_1^*}=|\alpha|_{g_2^*}$ for every
$\alpha\in T_{F(x)}^*M_2$ by homogeneity. Hence $dF_x$ is a linear
isometry.

The function $c$ is constant on the connected interior. For $p\in\Sigma$
and small $t>0$, the collar estimate \eqref{eq:normal-focus-time-bounds}
gives $F(x_p(t))=y_p(s_*)$ with $t/2<s_*<2t$. Evaluating
\eqref{eq:focus-profile-shift} at this $p$ yields
\[
c(x_p(t))=d_2(y_p(s_*),p)-d_1(x_p(t),p)=s_*-t\longrightarrow0
\qquad(t\downarrow0).
\]
Thus $c=0$ on $M_1^\circ$. In particular, $s_*=t$ on the collar and
$F(x_p(t))=y_p(t)$. In the two inward normal coordinate systems,
$F$ therefore extends smoothly to $t=0$ as the given boundary
identification.

By continuity, $d_2(F(x),p)=d_1(x,p)$ for all $x\in M_1$ and
$p\in\Sigma$. Applying Lemma~\ref{lem:distance-from-boundary-profiles}
in the two manifolds gives
\[
\begin{aligned}
d_2(F(x),F(x'))
&=\max_{p\in\Sigma}\bigl|d_2(F(x),p)-d_2(F(x'),p)\bigr|\\
&=\max_{p\in\Sigma}\bigl|d_1(x,p)-d_1(x',p)\bigr|
=d_1(x,x')
\qquad(x,x'\in M_1).
\end{aligned}
\]
In particular, $F$ is injective. Its interior image is open in
$M_2^\circ$ by local invertibility, and it is closed there because
\[
F(M_1^\circ)=F(M_1)\cap M_2^\circ
\]
and $F(M_1)$ is compact. Connectedness of $M_2^\circ$ gives
$F(M_1^\circ)=M_2^\circ$. The inverse is smooth in the interior by
local invertibility and near $\Sigma$ by the normal-coordinate
description. The identity $F^*g_2=g_1$ on the interior extends to
$\Sigma$ by continuity, proving \textup{(i)}.

\medskip
\noindent\textbf{(i) $\Rightarrow$ (iii).}
Assume \textup{(i)} and put $z=F(x)$. The boundary values of $F$ give
\[
R(x,y,p)=d_2(y,p)-d_2(z,p).
\]
For $y\ne z$, first variation gives
\[
d_pR(x,y,p)=0
\quad\Longleftrightarrow\quad
\xi_2(z,p)=\xi_2(y,p).
\]
These tangential covectors determine the inward unit covectors
uniquely. Hence the equality holds precisely when the geodesics
from $p$ to $z$ and $y$ lie on the same inward ray. By simplicity,
this occurs exactly at the two boundary endpoints of the geodesic
through $z$ and $y$ extended in both directions, as in
\cite[proof of Theorem~2]{deHoopIlmavirtaLassasSaksalaSources2023}.
The endpoints are distinct because this geodesic segment is nonconstant
and minimizing.
Thus there are exactly two critical points whenever $y\ne F(x)$.
The graph $\{(x,F(x)):x\in M_1^\circ\}$ has zero product Riemannian
volume by Fubini's theorem, which proves \textup{(iii)}.

\medskip
\noindent\textbf{(iii) $\Rightarrow$ (ii).}
Suppose that \textup{(ii)} fails. The matched-ray argument in
Section~\ref{subsec:matched-geodesic-hessian} then gives an interior
pair $(x_0,y_0)$ and $p_0\in\Sigma$ such that $d_pR(x_0,y_0,p_0)=0$
and $\operatorname{Hess}_{\Sigma,p_0}R(x_0,y_0,\cdot)$ is invertible and
indefinite.
In local coordinates on $\Sigma$ near $p_0$, consider the system
whose components are the first derivatives of $R$ in those
coordinates. At $(x_0,y_0,p_0)$ its Jacobian in the boundary
variable is the Hessian matrix, since the boundary differential
vanishes. The implicit function theorem gives an open neighborhood
$\mathcal U\subset M_1^\circ\times M_2^\circ$ of $(x_0,y_0)$ and a
smooth map $P\colon\mathcal U\to\Sigma$ satisfying
\[
P(x_0,y_0)=p_0,\qquad d_pR(x,y,P(x,y))=0.
\]
After shrinking $\mathcal U$, the Hessian at $P(x,y)$ remains
invertible and indefinite.

For each $(x,y)\in\mathcal U$, the function $R(x,y,\cdot)$ attains
its minimum and maximum on the compact boundary $\Sigma$. Near
$P(x,y)$ the indefinite Hessian gives values both below and above
$R(x,y,P(x,y))$. The minimum, maximum, and saddle therefore give
three distinct critical points for every pair in $\mathcal U$.
Since $\mathcal U$ is nonempty and open, it has positive product
Riemannian volume. This contradicts \textup{(iii)}.
\end{proof}

\section{Proof of Theorem~\ref{thm:semidefinite-critical-zeros}}
\label{sec:proof-critical-zeros}

We first prove the implication \textup{(ii)} $\Rightarrow$ \textup{(i)} in
Theorem~\ref{thm:semidefinite-critical-zeros}.

\subsection{The cosphere correspondence and the boundary collar}
\label{subsec:cosphere-correspondence}

The common boundary distance gives a common induced boundary metric
and common lens data by Section~\ref{subsec:lens-data}. Write
$\mathcal L(p,\xi)=(q,\zeta,\ell)$, where $\ell$
is the travel time and $\zeta$ is the outgoing tangential covector at $q$.

Let $\gamma_i(p,\xi,t)$ denote the unit-speed geodesic in $M_i$ issued
from $p$ with tangential incoming covector $\xi$. The common domain is
\[
\mathcal D=\bigl\{(p,\xi,t):p\in\Sigma,\ \xi\in T_p^*\Sigma,\
       |\xi|<1,\ 0<t<\ell(p,\xi)\bigr\},
\]
where the norm is taken in the induced boundary metric and $\ell$ is
smooth by transversality of the exit. For $i=1,2$, define
\[
\Phi_i\colon\mathcal D\longrightarrow S^*M_i^\circ,\qquad
\Phi_i(p,\xi,t)=
\bigl(\gamma_i(p,\xi,t),g_i(\dot\gamma_i(p,\xi,t),\cdot)\bigr).
\]
The inverse follows the geodesic of an interior unit covector
backward to its first boundary point and records the entry point,
incoming tangential covector, and elapsed time. Nontrapping gives
finite hitting time, and transversality at the boundary makes the
inverse smooth. Thus $\Phi_i$ is a diffeomorphism. The resulting
cosphere correspondence is
\begin{equation}
\label{eq:matched-cosphere-map}
\Phi_2\circ\Phi_1^{-1}(x,\theta)=(y(x,\theta),\eta(x,\theta)),
\qquad \theta\in S_x^*M_1.
\end{equation}

For fixed $x\in M_1^\circ$, Lemma~\ref{lem:boundary-cosphere} identifies
$\Sigma$ with $S_x^*M_1$ by $p\mapsto\eta_1(x,p)$. In this
parametrization, write
\[
(y(x,p),\eta(x,p))
=(\Phi_2\circ\Phi_1^{-1})(x,\eta_1(x,p)).
\]
The rays from $p$ to $x$ and to $y(x,p)$ have the same incoming
tangential covector and the same length $d_1(x,p)$. Together with
first variation, these equalities give
\begin{equation}
\label{eq:matched-critical-zero-identities}
\begin{aligned}
R(x,y(x,p),p)&=0,\\
d_pR(x,y(x,p),p)&=0,\\
d_yR(x,y(x,p),p)&=\eta(x,p).
\end{aligned}
\end{equation}
Reversing the source chord replaces $(p,\xi,t)$ by
$(q,-\zeta,\ell-t)$. Since the two lens data sets agree, the same
change reverses the target chord. In particular,
\begin{equation}
\label{eq:matched-cosphere-reversal}
y(x,-\theta)=y(x,\theta),\qquad
\eta(x,-\theta)=-\eta(x,\theta).
\end{equation}

Since the boundary is strictly convex, the collar consequence of Proposition~\ref{prop:local-boundary-rigidity}
gives an isometry $F_{\mathrm{col}}\colon C_1\to C_2$ between boundary
collars extending the boundary identification. For $x$ in a smaller
collar of $\Sigma$ in $M_1$, every geodesic through $x$ has at least
one of its two segments from $x$ to the boundary contained in $C_1$.
Otherwise there are points $x_j$ approaching $\Sigma$ and unit
directions $v_j$ for which neither segment is contained in $C_1$.
By compactness, pass to a subsequence with $x_j\to p\in\Sigma$
and $v_j\to v$. After reversing the directions if necessary, the
limit $v$ points outwards or is tangent to $\Sigma$. Extend
$g_1$ across the boundary near $p$. The extended geodesic from
$(p,v)$ leaves $M_1$ for small positive time. In the tangent case
this follows from strict convexity, which gives a strictly negative
second derivative of an inward-positive boundary defining
function along the geodesic at $p$. Choose $\delta>0$ so that the
extended geodesic ends outside $M_1$ at time $\delta$ and stays on
$[0,\delta]$ in a neighborhood whose intersection with $M_1$ lies
in $C_1$. By smooth dependence, for large $j$ the geodesic from
$(x_j,v_j)$ therefore hits $\Sigma$ by time $\delta$, with the
segment up to its first hit contained in $C_1$. This is a contradiction.

Orient a chord through $x$ from the endpoint of the segment
contained in $C_1$. The isometry $F_{\mathrm{col}}$ carries that
segment to the target geodesic with the same incoming tangential
covector and elapsed time. It therefore gives the target point
$F_{\mathrm{col}}(x)$ and transports the corresponding terminal
covector by the inverse transpose of its differential. By
\eqref{eq:matched-cosphere-reversal}, the same statements hold in
the reverse orientation. Hence on the smaller collar the
correspondence \eqref{eq:matched-cosphere-map} satisfies
\[
y(x,\theta)=F_{\mathrm{col}}(x),\qquad
\eta(x,\theta)=
\bigl((dF_{\mathrm{col}})_x^{-1}\bigr)^*\theta
\qquad(\theta\in S_x^*M_1).
\]

Define
\[
U_1=\{x\in M_1^\circ:y(x,p)\text{ is independent of }p\in\Sigma\}.
\]
The smaller interior collar lies in $U_1$ and is connected because
$\Sigma$ is connected. Let $U_0$ be the connected component of
$\operatorname{int}(U_1)$ containing that collar, with the interior
taken relative to $M_1^\circ$.
Continuity of $y(x,p)$ implies that $U_1$ is closed relative to
$M_1^\circ$, so
$\overline{U_0}\cap M_1^\circ\subset U_1$. For $x\in U_1$ define
$F(x)=y(x,p)$ for any $p\in\Sigma$. Fixing one $p$ shows that $F$ is
smooth on $U_0$. On the collar it agrees with $F_{\mathrm{col}}$,
and throughout $U_1$ the matched travel times give
$d_2(F(x),p)=d_1(x,p)$ for every $p\in\Sigma$.

Suppose that $U_0$ has a boundary point $x_0$ in $M_1^\circ$ and fix
such a point. Since $x_0\in U_1$, we can set $y_0=F(x_0)$. The goal of
the next few subsections is to show that every $x$ sufficiently close
to $x_0$ belongs to $U_1$. A connected open neighborhood of $x_0$
contained in $U_1$ would then lie in $U_0$, since it meets $U_0$.

\subsection{Angular coordinates near a limit point}
\label{subsec:angular-coordinates}

For the local constructions in this subsection and the next, consider
two simple manifolds with identified boundary $\Sigma$. The input
is a pair $x_0\in M_1^\circ$ and $y_0\in M_2^\circ$ with a common
distance profile
\begin{equation}
\label{eq:common-interior-profile}
d_1(x_0,p)=d_2(y_0,p)\qquad(p\in\Sigma).
\end{equation}
This holds for the pair selected in
Section~\ref{subsec:cosphere-correspondence}. Differentiating
\eqref{eq:common-interior-profile} along $\Sigma$ gives
$\xi_1(x_0,p)=\xi_2(y_0,p)$ as covectors in $T_p^*\Sigma$ by first
variation.

For $(x,p)$ near $\{x_0\}\times\Sigma$, launch the target ray in $M_2$
with tangential covector $\xi_1(x,p)$ at $p$ and run it for time
$d_1(x,p)$. Denote its endpoint and terminal unit covector by
$y(x,p)$ and $\eta(x,p)$. At $x=x_0$ this is the ray to $y_0$,
so the covector has norm less than one in the dual of the boundary
metric of $M_2$ and the elapsed time is strictly below the first exit
time. The admissible launch data form an open set by transversality
and smooth dependence of the geodesic flow. Compactness of $\Sigma$
therefore gives a neighborhood $V$ of $x_0$ on which the matching is
defined and smooth for every $p\in\Sigma$. The matching agrees with
\eqref{eq:matched-cosphere-map} when that global correspondence is
available. The two matched ray segments have equal length and equal
incoming tangential covector, so the identities
\eqref{eq:matched-critical-zero-identities} follow by first variation.

Choose target coordinates $e=(e^1,\ldots,e^n)$ on a neighborhood $W$
of $y_0$. Shrink $V$ so that $y(x,p)\in W$ for every
$(x,p)\in V\times\Sigma$.

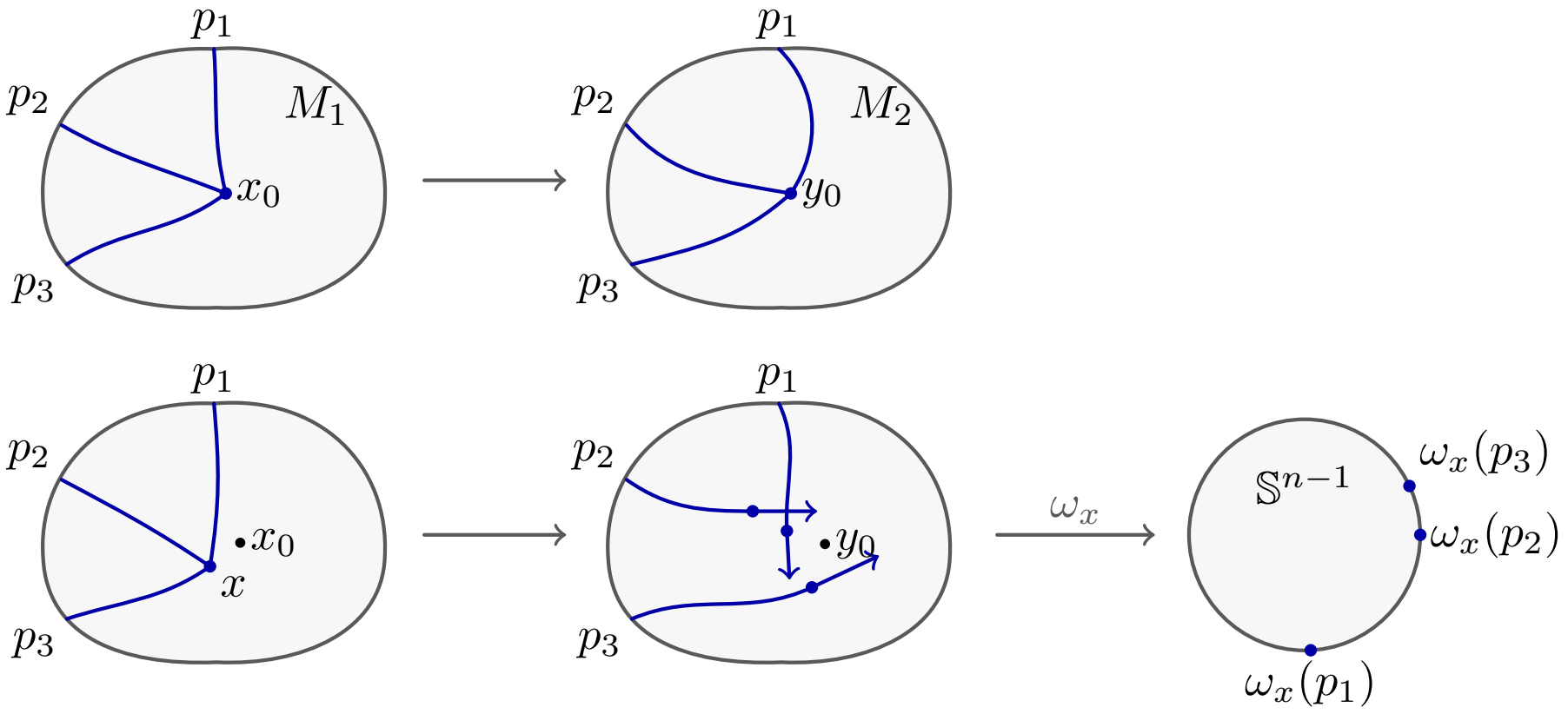
\begin{figure}[htbp]
\centering
\begin{tikzpicture}[
  line cap=round,line join=round,
  every node/.style={font=\small,inner sep=2pt},
  outline/.style={draw=black!65,thick,fill=black!3},
  ray/.style={draw=blue!65!black,thick},
  point/.style={fill=blue!65!black}
]
  \newcommand{\angularmanifold}{%
    \path[outline] (0,1) .. controls (0.81,1.07) and (1.34,0.53) .. (1.30,-0.17)
      .. controls (1.28,-0.73) and (0.68,-1.00) .. (0.02,-0.97)
      .. controls (-0.72,-1.00) and (-1.27,-0.77) .. (-1.30,-0.18)
      .. controls (-1.35,0.47) and (-0.86,1.04) .. (0,1);
    \node[above] at (0,1) {$p_1$};
    \node[above left] at (-1.16,0.42) {$p_2$};
    \node[below left] at (-1.12,-0.64) {$p_3$};
  }
  \begin{scope}[shift={(0,1.35)}]
    \angularmanifold
    \draw[ray] (0,1) to[out=-86,in=104] (0.09,-0.10);
    \draw[ray] (-1.16,0.42) to[out=-30,in=158] (0.09,-0.10);
    \draw[ray] (-1.12,-0.64) to[out=33,in=217] (0.09,-0.10);
    \fill[point] (0.09,-0.10) circle (1.35pt) node[right] {$x_0$};
    \node at (0.78,0.57) {$M_1$};
  \end{scope}
  \draw[->,thick,black!65] (1.60,1.35) -- (2.68,1.35);
  \begin{scope}[shift={(4.3,1.35)}]
    \angularmanifold
    \draw[ray] (0,1) to[out=-45,in=56] (0.09,-0.10);
    \draw[ray] (-1.16,0.42) to[out=-49,in=170] (0.09,-0.10);
    \draw[ray] (-1.12,-0.64) to[out=14,in=222] (0.09,-0.10);
    \fill[point] (0.09,-0.10) circle (1.35pt) node[right] {$y_0$};
    \node at (0.78,0.57) {$M_2$};
  \end{scope}
  \begin{scope}[shift={(0,-1.35)}]
    \angularmanifold
    \draw[ray] (0,1) to[out=-85,in=81] (-0.03,-0.24);
    \draw[ray] (-1.16,0.42) to[out=-28,in=146] (-0.03,-0.24);
    \draw[ray] (-1.12,-0.64) to[out=18,in=215] (-0.03,-0.24);
    \fill[point] (-0.03,-0.24) circle (1.35pt) node[below right] {$x$};
    \fill (0.20,-0.06) circle (1.1pt) node[right] {$x_0$};
  \end{scope}
  \draw[->,thick,black!65] (1.60,-1.35) -- (2.68,-1.35);
  \begin{scope}[shift={(4.3,-1.35)}]
    \angularmanifold
    \draw[ray] (0,1) to[out=-65,in=93] (0.06,0.03);
    \draw[ray] (-1.16,0.42) to[out=-35,in=180] (-0.20,0.18);
    \draw[ray] (-1.12,-0.64) to[out=23,in=205] (0.25,-0.40);
    \draw[ray,->] (0.06,0.03) -- (0.08,-0.34);
    \draw[ray,->] (-0.20,0.18) -- (0.29,0.18);
    \draw[ray,->] (0.25,-0.40) -- (0.76,-0.16);
    \foreach \a/\b in {0.06/0.03,-0.20/0.18,0.25/-0.40}
      \fill[point] (\a,\b) circle (1.35pt);
    \fill (0.35,-0.07) circle (1.1pt) node[right] {$y_0$};
  \end{scope}
  \draw[->,thick,black!65] (5.96,-1.35) -- (7.16,-1.35)
    node[midway,above] {$\omega_x$};
  \begin{scope}[shift={(8.30,-1.35)}]
    \draw[outline] (0,0) circle (0.88);
    \node at (0,0.38) {$\mathbb S^{n-1}$};
    \fill[point] (273:0.88) circle (1.35pt) node[below] {$\omega_x(p_1)$};
    \fill[point] (0:0.88) circle (1.35pt) node[right] {$\omega_x(p_2)$};
    \fill[point] (25:0.88) circle (1.35pt) node[above right] {$\omega_x(p_3)$};
  \end{scope}
\end{tikzpicture}
\caption{Three pairs of matched geodesics at $x_0$ (top) and at a nearby $x$
(bottom). At $x_0$ all target geodesics reach $y_0$ at the matching
times. For nearby $x$ their matched points may differ. The terminal
covectors, shown as arrows at these points, give directions on
$\mathbb S^{n-1}$ after normalization in the target chart.}
\label{fig:angular-correspondence}
\end{figure}

For a covector $\eta=\sum_{j=1}^n b_j\,de^j$ based in $W$, write
$\eta_{\mathrm{Euc}}=(b_1,\ldots,b_n)$ for its coordinate vector
and $|\eta|_{\mathrm{Euc}}$ for its Euclidean norm. Define
\begin{equation}\label{eq:normalized-covector}
\omega_x(p)=\frac{\eta_{\mathrm{Euc}}(x,p)}
                  {|\eta(x,p)|_{\mathrm{Euc}}}
\in\mathbb S^{n-1}.
\end{equation}
Figure~\ref{fig:angular-correspondence} depicts the correspondence at
$x_0$ and the angular parametrization at a nearby point.

At $x_0$ the matched endpoint is $y_0$ for every $p$, so
$\eta(x_0,p)=\eta_2(y_0,p)$. The map $p\mapsto\eta_2(y_0,p)$ is a
diffeomorphism onto $S_{y_0}^*M_2$ by Lemma~\ref{lem:boundary-cosphere}.
Radial normalization in the chosen coordinates identifies this
cosphere with $\mathbb S^{n-1}$, so $\omega_{x_0}$ is a diffeomorphism.

The map $(x,p)\mapsto\omega_x(p)$ is smooth. After shrinking $V$,
compactness of $\Sigma$ ensures that $d_p\omega_x$ is invertible
at every $p\in\Sigma$ for each $x\in V$. Thus $\omega_x$ is a local
diffeomorphism with compact domain, so it is a covering of
$\mathbb S^{n-1}$. Since $\Sigma$ is connected and $\mathbb S^{n-1}$
is simply connected for $n\geq3$, this covering is a diffeomorphism.
The inverse also depends smoothly on $x$, by applying the inverse
function theorem to $(x,p)\mapsto(x,\omega_x(p))$.

For a fixed $x\in V$, omit $x$ from the notation and write
\[
p(\omega)=\omega_x^{-1}(\omega),\qquad
Y(\omega)=e\bigl(y(x,p(\omega))\bigr),\qquad
\eta(\omega)=\eta_{\mathrm{Euc}}(x,p(\omega)).
\]
In the target chart, $R(x,Y,p)$ denotes $R(x,e^{-1}(Y),p)$.
We retain the notation $d_yR$ for its differential in the second
variable, expressed in these coordinates.
In this notation,
\begin{equation}
\label{eq:angular-covector}
\eta(\omega)=|\eta(\omega)|_{\mathrm{Euc}}\,\omega .
\end{equation}
All three quantities depend smoothly on $x$ and $\omega$, with
$Y(\omega)=e(y_0)$ for every $\omega$ at $x=x_0$.

\subsection{Convex bodies and volume variation}
\label{subsec:convex-volume-variation}

Fix $x\in V$ and consider the perturbation of the unit sphere
\[
X_\epsilon(\omega)=\omega+\epsilon Y(\omega),\qquad
\omega\in\mathbb S^{n-1}.
\]
We show that $X_\epsilon$ parametrizes the boundary of a convex body
$K_\epsilon$ for small $|\epsilon|$ and compute the variation of its
volume through second order.

We first compute the differential of $Y$. Put
$\rho(\omega)=|\eta(\omega)|_{\mathrm{Euc}}>0$, the Euclidean norm of
the coordinate vector of the terminal covector.
In the notation of Section~\ref{subsec:angular-coordinates}, the
identities \eqref{eq:matched-critical-zero-identities} and
\eqref{eq:angular-covector} give
\[
R(x,Y(\omega),p(\omega))=0,\qquad
d_pR(x,Y(\omega),p(\omega))=0,\qquad
d_yR(x,Y(\omega),p(\omega))=\rho(\omega)\omega .
\]
Differentiating the first identity in a direction
$a\in T_\omega\mathbb S^{n-1}$ gives
\[
0=d_yR[d_\omega Y[a]]+d_pR[d_\omega p[a]]
=\rho(\omega)\,\omega\cdot d_\omega Y[a].
\]
Thus $d_\omega Y$ takes values in $\omega^\perp=T_\omega\mathbb S^{n-1}$.

\begin{lemma}[Decomposition and differential of $Y$]
\label{lem:angular-endpoint-differential}
Let $Y\colon\mathbb S^{n-1}\to\mathbb R^n$ be smooth and suppose
$d_\omega Y$ takes values in $\omega^\perp$ for each $\omega$. Set
$f(\omega)=Y(\omega)\cdot\omega$. Then
\begin{equation}
\label{eq:angular-Y-decomposition}
Y(\omega)=f(\omega)\omega+\nabla f(\omega).
\end{equation}
Viewing the Hessian as an endomorphism for the round metric, we have
\begin{equation}
\label{eq:angular-endpoint-differential}
d_\omega Y=L_f(\omega),\qquad L_f=\nabla^2f+f\,\mathrm{Id}.
\end{equation}
In particular, $d_\omega Y$ is self-adjoint on $T_\omega\mathbb S^{n-1}$.
\end{lemma}

\begin{proof}
For $a\in T_\omega\mathbb S^{n-1}$,
\[
d_\omega f[a]=d_\omega Y[a]\cdot\omega+Y(\omega)\cdot a
=Y(\omega)\cdot a .
\]
The round gradient of $f$ is therefore the tangential projection of
$Y(\omega)$, giving \eqref{eq:angular-Y-decomposition}.
Write $D_a$ for the Euclidean derivative of a vector-valued map on
the sphere in the direction $a$. The tangential part of $D_a\nabla f$
is $\nabla_a\nabla f$. Differentiating $\nabla f\cdot\omega=0$ gives
its normal component
\[
(D_a\nabla f)\cdot\omega=-\nabla f\cdot a=-d_\omega f[a].
\]
Since $D_a\omega=a$, differentiating \eqref{eq:angular-Y-decomposition}
yields
\[
\begin{aligned}
d_\omega Y[a]
&=D_a(f\omega)+D_a\nabla f\\
&=\bigl(d_\omega f[a]\,\omega+f(\omega)a\bigr)
  +\bigl(\nabla_a\nabla f-d_\omega f[a]\,\omega\bigr)\\
&=f(\omega)a+\nabla_a\nabla f.
\end{aligned}
\]
This proves \eqref{eq:angular-endpoint-differential}. The symmetry of
the round Hessian gives self-adjointness.
\end{proof}

Applying Lemma~\ref{lem:angular-endpoint-differential} to the endpoint
map gives $d_\omega X_\epsilon=\mathrm{Id}+\epsilon L_f(\omega)$.

By \eqref{eq:angular-Y-decomposition}, we now have
\[
X_\epsilon=(1+\epsilon f)\omega+\epsilon\nabla f
=(1+\epsilon f)\omega+\nabla(1+\epsilon f).
\]
The ball is uniformly strictly convex, so the matrix
$\mathrm{Id}+\epsilon L_f$ associated with $1+\epsilon f$ stays
positive definite for small $|\epsilon|$ by compactness. The
support function of a convex body $K$ in a unit direction $\omega$
is $\max_{z\in K}z\cdot\omega$. The support-function criterion applied
to $1+\epsilon f$ gives the body $K_\epsilon$~\cite[Lemma~2.1]{ShenfeldVanHandel2019}, with
$K_0$ the Euclidean unit ball $B$.
Thus $K_\epsilon$ is a smooth strictly convex body, $X_\epsilon$
parametrizes its boundary by outward unit normals, and $1+\epsilon f$
is its support function.

Write $\mathcal V(\epsilon)=\operatorname{Vol}(K_\epsilon)$ and let
$d\omega$ denote round area measure. The standard support-function
formula for volume~\cite[Lemma~2.3]{ShenfeldVanHandel2019} gives
\begin{equation}
\label{eq:perturbed-ball-volume}
\mathcal V(\epsilon)=\frac1n\int_{\mathbb S^{n-1}}
(1+\epsilon f)\det(\mathrm{Id}+\epsilon L_f)\,d\omega .
\end{equation}
Specializing the standard mixed-volume formulas to the unit
ball~\cite[Corollary~2.5 and Section~6.3]{ShenfeldVanHandel2019} gives
\begin{equation}
\label{eq:perturbed-ball-volume-expansion}
\mathcal V(\epsilon)
=\operatorname{Vol}(B)+\epsilon\int_{\mathbb S^{n-1}} f\,d\omega
+\frac{\epsilon^2}{n-2}\int_{\mathbb S^{n-1}}\sigma_2(L_f)\,d\omega
+O(\epsilon^3).
\end{equation}
Here $\sigma_2(L_f)$ is the second elementary symmetric function of
the eigenvalues of $L_f$. Both formulas are derived in detail in
Appendix~\ref{app:perturbed-ball-volume}.

\subsection{What lens data and Hessian assumption give us}
\label{subsec:constant-width-second-variation}

We first show what equal lens data give us about the volume variation and the width of $K_\epsilon$.
\begin{lemma}[Lens data and constant width]
\label{lem:lens-constant-width}
Assume that the lens data agree and fix $x\in V$. The angular
parametrization satisfies
\begin{equation}
\label{eq:angular-reversal}
Y(-\omega)=Y(\omega),\qquad \eta(-\omega)=-\eta(\omega).
\end{equation}
Consequently $f$ is odd, $\mathcal V'(0)=0$, and $K_\epsilon$ has
constant width $2$ for all sufficiently small $|\epsilon|$.
\end{lemma}

\begin{proof}
Put $p=p(\omega)$ and let $q$ be the other boundary endpoint of the
source chord through $p$ and $x$. Since $\eta_1(x,q)=-\eta_1(x,p)$,
the lens reversal identity \eqref{eq:matched-cosphere-reversal} gives
\[
(y(x,q),\eta(x,q))=(y(x,p),-\eta(x,p)).
\]
Consequently,
\[
\omega_x(q)
=\frac{\eta_{\mathrm{Euc}}(x,q)}{|\eta(x,q)|_{\mathrm{Euc}}}
=-\frac{\eta_{\mathrm{Euc}}(x,p)}{|\eta(x,p)|_{\mathrm{Euc}}}
=-\omega,
\qquad q=p(-\omega).
\]
The definitions of $Y$ and $\eta$ give
\[
\begin{aligned}
Y(-\omega)&=e\bigl(y(x,q)\bigr)=e\bigl(y(x,p)\bigr)=Y(\omega),\\
\eta(-\omega)&=\eta_{\mathrm{Euc}}(x,q)
=-\eta_{\mathrm{Euc}}(x,p)=-\eta(\omega).
\end{aligned}
\]
It follows that $f(\omega)=Y(\omega)\cdot\omega$ is odd. Its integral
over $\mathbb S^{n-1}$ is zero, so $\mathcal V'(0)=0$ by
\eqref{eq:perturbed-ball-volume-expansion}. The body $K_\epsilon$
has constant width $2$ because the distance between its supporting
hyperplanes with outward normals $\omega$ and $-\omega$ is
\[
(1+\epsilon f(\omega))+(1+\epsilon f(-\omega))=2 .
\]
\end{proof}

Next, we relate $L_f$ to the boundary Hessian at a matched critical zero.
Fix $x\in V$ and $\omega\in\mathbb S^{n-1}$, and let
$a\in T_\omega\mathbb S^{n-1}$ be a unit eigenvector of
$L_f(\omega)=d_\omega Y$ with eigenvalue $\lambda$. Put
$v=d_\omega p[a]$. All derivatives of $R$ below are evaluated at
$(x,Y(\omega),p(\omega))$. In target derivatives, $a$ represents a
tangent vector in the target coordinates, and $d_y^2R$ is the ordinary
second derivative in those coordinates.

Differentiate $d_pR=0$ in the direction $a$ and pair with $v$.
The derivative in the boundary variable is the boundary Hessian
since $p=p(\omega)$ is critical. Thus
\begin{equation}
\label{eq:angular-boundary-differentiation}
0=\operatorname{Hess}_{\Sigma,p}R[v,v]
+\lambda\,d_y d_pR[a,v].
\end{equation}
Differentiating $d_yR=\rho(\omega)\omega$ in the direction $a$
and pairing with $a$ gives
\begin{equation}
\label{eq:angular-target-differentiation}
\lambda\,d_y^2R[a,a]+d_p d_yR[v,a]
=\bigl(d_\omega\rho[a]\omega+\rho a\bigr)\cdot a
=\rho(\omega).
\end{equation}
Here $a\cdot\omega=0$ and $|a|=1$. The mixed derivatives agree, so
\eqref{eq:angular-boundary-differentiation} and
\eqref{eq:angular-target-differentiation} yield
\begin{equation}
\label{eq:angular-hessian-eigenvalue}
\operatorname{Hess}_{\Sigma,p}R[v,v]
=-\lambda\bigl(\rho(\omega)-\lambda\,d_y^2R[a,a]\bigr).
\end{equation}

\begin{proposition}[Semidefiniteness of the endpoint differential]
\label{prop:semidefinite-endpoint-differential}
Assume \textup{(ii)} of Theorem~\ref{thm:semidefinite-critical-zeros}.
For $x$ sufficiently close to $x_0$, $L_f(\omega)$ is semidefinite at
every $\omega\in\mathbb S^{n-1}$. If
$\lambda_1(\omega),\ldots,\lambda_{n-1}(\omega)$ are its eigenvalues, then
\begin{equation}
\label{eq:angular-sigma-two}
\sigma_2(L_f(\omega))
=\sum_{i<j}\lambda_i(\omega)\lambda_j(\omega)\geq 0
\qquad(\omega\in\mathbb S^{n-1}).
\end{equation}
\end{proposition}

\begin{proof}
The factor $\rho(\omega)-\lambda\,d_y^2R[a,a]$ in
\eqref{eq:angular-hessian-eigenvalue} is uniformly positive for $x$
sufficiently close to $x_0$. The positive quantity $\rho$ is bounded
away from zero there by continuity and compactness of $\mathbb S^{n-1}$.
After shrinking $V$, the matched points stay in a compact subset of the
interior target chart. The coordinate Hessian of $d_2(y,p)$ is smooth
on the product of this compact set with $\Sigma$, so $|d_y^2R[a,a]|$
is uniformly bounded for unit $a$. At $x=x_0$, $Y$
is constant. Smooth dependence on $x$ then gives $L_f(\omega)\to0$
uniformly in $\omega$ as $x\to x_0$.
In particular, $|\lambda|$ tends uniformly to zero.

By \textup{(ii)}, the boundary Hessian at the matched critical zero
is semidefinite. Applying \eqref{eq:angular-hessian-eigenvalue} to
each eigenvector shows that the nonzero eigenvalues of $L_f(\omega)$
all have the same sign, so each product in \eqref{eq:angular-sigma-two}
is nonnegative.
\end{proof}

To summarize what we have shown so far, for $x$ sufficiently close to $x_0$, Lemma~\ref{lem:lens-constant-width}
and Proposition~\ref{prop:semidefinite-endpoint-differential} give the
following for all small $|\epsilon|$.
\begin{enumerate}
\item The convex body $K_\epsilon$ has constant width $2$.
\item Since $f$ is odd, the volume expansion
\eqref{eq:perturbed-ball-volume-expansion} has the form
\[
\mathcal V(\epsilon)=\operatorname{Vol}(B)
+\frac{\epsilon^2}{n-2}\int_{\mathbb S^{n-1}}\sigma_2(L_f)\,d\omega
+O(\epsilon^3).
\]
\item The operator $L_f(\omega)=d_\omega Y$ is semidefinite and
$\sigma_2(L_f(\omega))\geq 0$ for every $\omega\in\mathbb S^{n-1}$.
\end{enumerate}

\subsection{Proof of Theorem~\ref{thm:semidefinite-critical-zeros}}
\label{subsec:critical-zeros-continued}

We now use the volume bound for bodies of constant width to show that
the endpoint map is independent of the direction near $x_0$.

\begin{proof}[Proof of Theorem~\ref{thm:semidefinite-critical-zeros}]
\textbf{(ii) $\Rightarrow$ (i).}
To show $U_0$ is relatively closed, suppose $x_0\in\partial U_0\cap M_1^\circ$
and take a connected open
neighborhood $V$ of $x_0$ small enough for
Proposition~\ref{prop:semidefinite-endpoint-differential} to apply for
every $x\in V$. Fix $x\in V$ and use the notation of
Section~\ref{subsec:convex-volume-variation}.
Since $K_\epsilon$ has constant width $2$, the support functions of
$K_\epsilon$ and $-K_\epsilon$ sum to the constant $2$. Support functions
add under Minkowski addition, so $K_\epsilon+(-K_\epsilon)=2B$.
The Brunn--Minkowski inequality then gives
\[
2\operatorname{Vol}(B)^{1/n}
=\operatorname{Vol}\bigl(K_\epsilon+(-K_\epsilon)\bigr)^{1/n}
\geq 2\mathcal V(\epsilon)^{1/n}.
\]
Thus $\mathcal V(\epsilon)\leq\operatorname{Vol}(B)$. Subtracting
$\operatorname{Vol}(B)$ in the expansion
\eqref{eq:perturbed-ball-volume-expansion}, dividing by $\epsilon^2$,
and letting $\epsilon\to0$ gives
\[
0\geq\frac{1}{n-2}\int_{\mathbb S^{n-1}}\sigma_2(L_f)\,d\omega
\geq 0.
\]
Here the linear term vanishes by Lemma~\ref{lem:lens-constant-width},
and the last inequality follows from
\eqref{eq:angular-sigma-two}. Since $\sigma_2(L_f)$ is continuous
and nonnegative, it vanishes everywhere.

At each $\omega$, every pairwise product of eigenvalues of
$L_f(\omega)$ is nonnegative by semidefiniteness. Their sum vanishes,
so at most one eigenvalue is nonzero. Consequently
\[
\det(\mathrm{Id}+\epsilon L_f)=1+\epsilon\operatorname{tr}L_f.
\]
The exact volume formula \eqref{eq:perturbed-ball-volume} becomes
\[
\begin{aligned}
\mathcal V(\epsilon)
&=\frac1n\int_{\mathbb S^{n-1}}
(1+\epsilon f)(1+\epsilon\operatorname{tr}L_f)\,d\omega\\
&=\operatorname{Vol}(B)
+\frac{\epsilon}{n}\int_{\mathbb S^{n-1}}(f+\operatorname{tr}L_f)\,d\omega
+\frac{\epsilon^2}{n}\int_{\mathbb S^{n-1}} f\operatorname{tr}L_f\,d\omega.
\end{aligned}
\]
Comparing this polynomial with \eqref{eq:perturbed-ball-volume-expansion},
the linear coefficient vanishes by oddness of $f$, and the quadratic
coefficient is $\frac{1}{n-2}\int_{\mathbb S^{n-1}}\sigma_2(L_f)\,d\omega$,
which vanishes by the preceding argument. Thus
$\mathcal V(\epsilon)=\operatorname{Vol}(B)$ for every sufficiently small
$|\epsilon|$.

Fix such an $\epsilon\neq 0$. It is classical that a convex body of
constant width with the same volume as the ball of that width is a
translate of the ball~\cite[Proposition~2.1]{Howard2006}. We include
the argument for completeness. Equality in the Brunn--Minkowski
inequality gives that $K_\epsilon$ and $-K_\epsilon$ are
homothetic~\cite[Theorem~1.1]{Klain2011}. Their volumes are equal and
positive, so $-K_\epsilon=K_\epsilon+c$ for some $c\in\mathbb R^n$.
By convexity, $K_\epsilon+K_\epsilon=2K_\epsilon$, and hence
\[
2B=K_\epsilon+(-K_\epsilon)=2K_\epsilon+c.
\]
Thus $K_\epsilon=B+b$ with $b=-c/2$. Its boundary point with outward
unit normal $\omega$ is $b+\omega$. Comparing with
$X_\epsilon(\omega)=\omega+\epsilon Y(\omega)$ gives
$Y(\omega)=b/\epsilon$ for every $\omega$.

Since $\omega_x\colon\Sigma\to\mathbb S^{n-1}$ is a diffeomorphism,
$y(x,p)$ is independent of $p$. This holds for every $x\in V$, so
$V\subset U_1$. The connected open set $V$ meets $U_0$ and therefore
lies in $U_0$, contrary to $x_0\in\partial U_0$. It follows that $U_0$
is both open and closed in $M_1^\circ$. Since it contains the collar
and $M_1^\circ$ is connected, $U_0=M_1^\circ$.

The resulting smooth map $F\colon M_1^\circ\to M_2^\circ$ agrees
with $F_{\mathrm{col}}$ near the boundary and hence extends smoothly
to $M_1$ with $F|_\Sigma=\mathrm{Id}$. The matched travel times give
\[
d_2(F(x),p)=d_1(x,p)\qquad (x\in M_1,\ p\in\Sigma),
\]
with the identity on $\Sigma$ following by continuity. Differentiating
in $x$ in the interior gives
$(dF_x)^*\eta_2(F(x),p)=\eta_1(x,p)$. As $p$ varies over $\Sigma$,
Lemma~\ref{lem:boundary-cosphere} gives
\[
(dF_x)^*\bigl(S^*_{F(x)}M_2\bigr)=S^*_xM_1.
\]
Thus $(dF_x)^*$ preserves the dual norms by homogeneity, so $dF_x$
is a linear isometry. The same holds at the boundary, where $F$
agrees with the collar isometry.

Lemma~\ref{lem:distance-from-boundary-profiles} applied to the equal
profiles gives $d_2(F(x),F(x'))=d_1(x,x')$ for all $x,x'\in M_1$,
so $F$ is injective. The cosphere correspondence
\eqref{eq:matched-cosphere-map} is surjective and has base point
$y(x,\theta)=F(x)$ for every $\theta\in S_x^*M_1$, so its base points
fill $M_2^\circ$. Since $F$ maps $\Sigma$ onto $\Sigma$, it is
bijective. Its inverse is smooth by local invertibility in the
interior and by the collar isometry near the boundary. Hence $F$ is
the isometry in \textup{(i)}.

\medskip
\noindent\textbf{(i) $\Rightarrow$ (iii).}
Let $F$ be a boundary-fixing isometry and put $z=F(x)$. Then
$R(x,y,p)=d_2(y,p)-d_2(z,p)$. At a critical zero $p$, first variation
gives $\xi_2(y,p)=\xi_2(z,p)$, and the zero value gives
$d_2(y,p)=d_2(z,p)$. The tangential covector determines the full
inward unit covector, so the geodesics from $p$ to $y$ and $z$ have
the same initial conditions and travel time. Thus $y=z$.
Consequently $R(x,y,\cdot)$ vanishes identically, and its boundary
Hessian at $p$ is zero.

\medskip
\noindent\textbf{(iii) $\Rightarrow$ (ii).}
The zero bilinear form is semidefinite.
\end{proof}

\appendix
\makeatletter
\newcommand*{\appendix@section@number}{\appendixname~\thesection.}
\renewcommand*{\@seccntformat}[1]{%
  \ifcsname appendix@#1@number\endcsname
    \csname appendix@#1@number\endcsname
  \else
    \csname the#1\endcsname
  \fi\quad
}
\makeatother

\section{Volume variation about the unit ball}
\label{app:perturbed-ball-volume}

\begin{proposition}[Volume of the perturbed ball]
\label{prop:perturbed-ball-volume}
Let $n\geq 3$, let $B$ be the Euclidean unit ball, and let
$f\in C^\infty(\mathbb S^{n-1})$. For small $|\epsilon|$, let
$K_\epsilon$ be the convex body with support function $1+\epsilon f$.
Write $L_f=\nabla^2 f+f\,\mathrm{Id}$ as an endomorphism of the
tangent space using the round metric, and let $d\omega$ be round
area measure. The volume $\mathcal V(\epsilon)=\operatorname{Vol}(K_\epsilon)$
is a polynomial in $\epsilon$ for small $|\epsilon|$, with the exact
formula \eqref{eq:perturbed-ball-volume} and the second-order expansion
\eqref{eq:perturbed-ball-volume-expansion}. Its first variation is
\begin{equation}
\label{eq:perturbed-ball-first-variation}
\mathcal V'(\epsilon)=\int_{\mathbb S^{n-1}}
f\det(\mathrm{Id}+\epsilon L_f)\,d\omega .
\end{equation}
\end{proposition}

\begin{proof}
The positivity of $\mathrm{Id}+\epsilon L_f$ for small $|\epsilon|$
gives $K_\epsilon$ with outward-normal parametrization
$X_\epsilon(\omega)=(1+\epsilon f(\omega))\omega+\epsilon\nabla f(\omega)$
by the support-function criterion~\cite[Lemmas~2.1 and~2.3]{ShenfeldVanHandel2019}.
For $a\in T_\omega\mathbb S^{n-1}$ the Euclidean derivative is
\[
\begin{aligned}
d_\omega X_\epsilon[a]
&=(1+\epsilon f)a+\epsilon\nabla_a\nabla f
  +\epsilon(d_\omega f[a]-\nabla f\cdot a)\omega\\
&=(\mathrm{Id}+\epsilon L_f)a .
\end{aligned}
\]
For an orthonormal basis $a_1,\ldots,a_{n-1}$ of $\omega^\perp$, the
surface Jacobian is the square root of the Gram determinant of the
vectors $d_\omega X_\epsilon[a_i]$. Since the differential on
$\omega^\perp$ has positive determinant,
\[
J_{X_\epsilon}(\omega)
=\sqrt{\det\bigl[
d_\omega X_\epsilon[a_i]\cdot d_\omega X_\epsilon[a_j]
\bigr]_{i,j=1}^{n-1}}
=\det(\mathrm{Id}+\epsilon L_f(\omega)).
\]
Let $\nu$ be the outward unit normal and $dS$ the surface measure on
$\partial K_\epsilon$. The divergence of the vector field $z\mapsto z$
is $n$. Using $\nu(X_\epsilon(\omega))=\omega$ and
$X_\epsilon(\omega)\cdot\omega=1+\epsilon f(\omega)$ gives
\[
\begin{aligned}
\mathcal V(\epsilon)
&=\frac1n\int_{K_\epsilon}\operatorname{div}_z z\,dz
=\frac1n\int_{\partial K_\epsilon} z\cdot\nu(z)\,dS(z)\\
&=\frac1n\int_{\mathbb S^{n-1}}
(1+\epsilon f(\omega))J_{X_\epsilon}(\omega)\,d\omega.
\end{aligned}
\]
This proves \eqref{eq:perturbed-ball-volume}.

For the first variation, fix $\epsilon$ and extend the boundary
velocity $f(\omega)\omega+\nabla f(\omega)$ at $X_\epsilon(\omega)$
to a smooth compactly supported vector field $Z$ on $\mathbb R^n$.
For small $t$, the map $z\mapsto z+tZ(z)$ is an injective local
diffeomorphism by the bound $|t|\sup_z\|dZ_z\|<1$. It is proper because
it equals the identity off a compact set, so its image is open and
closed in $\mathbb R^n$ and hence it is a diffeomorphism. The map
carries $X_\epsilon(\omega)$ to $X_{\epsilon+t}(\omega)$, hence
$K_\epsilon$ to $K_{\epsilon+t}$. Differentiating its change-of-variables
formula for volume yields
\[
\begin{aligned}
\mathcal V'(\epsilon)
&=\left.\frac{d}{dt}\right|_{t=0}
\int_{K_\epsilon}\det(\mathrm{Id}+t\,dZ_z)\,dz\\
&=\int_{K_\epsilon}\operatorname{div}Z\,dz
=\int_{\partial K_\epsilon} Z\cdot\nu\,dS\\
&=\int_{\mathbb S^{n-1}} f(\omega)J_{X_\epsilon}(\omega)\,d\omega .
\end{aligned}
\]
The last equality uses
$(f(\omega)\omega+\nabla f(\omega))\cdot\omega=f(\omega)$.
This gives \eqref{eq:perturbed-ball-first-variation}.

Expanding the determinant in the eigenvalues of $L_f$ gives
\[
\det(\mathrm{Id}+\epsilon L_f)
=1+\epsilon\operatorname{tr}L_f+\epsilon^2\sigma_2(L_f)
+O(\epsilon^3).
\]
The first-variation formula gives
$\mathcal V'(0)=\int_{\mathbb S^{n-1}}f\,d\omega$ and
$\mathcal V''(0)=\int_{\mathbb S^{n-1}} f\,\operatorname{tr}L_f\,d\omega$.
The coefficient of $\epsilon^2$ in \eqref{eq:perturbed-ball-volume}
gives
\[
\frac n2\mathcal V''(0)
=\int_{\mathbb S^{n-1}}\bigl(\sigma_2(L_f)
  +f\,\operatorname{tr}L_f\bigr)\,d\omega
=\int_{\mathbb S^{n-1}}\sigma_2(L_f)\,d\omega+\mathcal V''(0).
\]
Hence
\[
\frac{\mathcal V''(0)}{2}
=\frac{1}{n-2}\int_{\mathbb S^{n-1}}\sigma_2(L_f)\,d\omega.
\]
Together with $\mathcal V(0)=\operatorname{Vol}(B)$ and the first
variation, this yields \eqref{eq:perturbed-ball-volume-expansion}.
The same coefficient
follows from the mixed-volume formula specialized to the unit
ball~\cite[Corollary~2.5 and Section~6.3]{ShenfeldVanHandel2019}.
\end{proof}

\end{document}